\documentclass[11pt, a4paper]{article}
\usepackage{amsmath}
\usepackage[english]{babel}
\usepackage{amsfonts}
\usepackage{enumerate}
\usepackage[pagewise,running]{lineno}
\usepackage{longtable}
\usepackage{float}
\usepackage{comment}
\usepackage{graphicx}
\usepackage[utf8]{inputenc}
\usepackage{amsthm,amssymb}
\usepackage{mathrsfs}
\usepackage{color}
\usepackage{algorithm}
\usepackage{longtable}
\usepackage{float}
\usepackage[colorlinks=true,linkcolor=blue,
citecolor=blue,urlcolor=blue]{hyperref}
\usepackage[top=1in, bottom=1in, left=1in, right=1in]{geometry}
\numberwithin{figure}{section}
\newtheorem{theorem}{Theorem}[section]
\newtheorem{lemma}[theorem]{Lemma}
\newtheorem{corollary}[theorem]{Corollary}

\newtheorem{example}[theorem]{Example}
\newtheorem{remark}[theorem]{Remark}
\newtheorem{definition}[theorem]{Definition}

\date{}
\begin{document}
\title{On the hulls of $\mathbb{F}_2RS$-cyclic codes
\footnotetext{Email:seema.22maz0010@iitrpr.ac.in 
 (S. Antil), sachiniitk93@gmail.com (S. Pathak), manju@iitrpr.ac.in 
 (M. Khan ).}}
	\author{{Seema Antil}$^{1}$, {Sachin Pathak}$^{2}$,  {Manju Khan}$^{1}$}
\date{
		\small{
	${}^{1}${Department of Mathematics,
Indian Institute of Technology Ropar,
Rupnagar, Punjab-140001, India.}\\ ${}^{2}${Department of Mathematics,
University of Allahabad, Prayagraj,
Uttar Pradesh-211002, India.}}\\
{}}
\maketitle
\begin{abstract}
Let $R=\mathbb{F}_2+u\mathbb{F}_2$ with $u^2=0$ and
$S=\mathbb{F}_2+u\mathbb{F}_2+u^2\mathbb{F}_2$ with
$u^3=0$ be two finite commutative chain rings.
In this article, we  focus on the hulls of non-separable free 
$\mathbb{F}_2RS$-cyclic codes which can be
viewed as $S[x]$-submodules of
$S_{r,s,t}
=
\frac{\mathbb{F}_2[x]}{\langle x^r-1\rangle}
\times
\frac{R[x]}{\langle x^s-1\rangle}
\times
\frac{S[x]}{\langle x^t-1\rangle}$,
where $r,s,t$ are pairwise coprime odd positive
integers. First, we study the generator polynomials
of non-separable free $\mathbb{F}_2RS$-cyclic
codes and their duals. Using these generator polynomials, we investigate the algebraic structure of the separable hulls
of non-separable $\mathbb{F}_2RS$-cyclic codes. We identify the $2$-dimensions of separable
hulls and provide enumeration formulas for
non-separable free $\mathbb{F}_2RS$-cyclic codes
with the hull of fixed $2$-dimension.
In addition, we investigate the average $2$-dimension
of separable hulls, denoted by
$\mathcal{E}(r,s,t)$.
We establish explicit formulas for $\mathcal{E}(r,s,t)$ and derive their lower and upper bounds.
Moreover, we demonstrate
that $\mathcal{E}(r,s,t)$  attain their
lower and upper bounds for particular choices of
$r$, $s$, and $t$. Finally, illustrative examples
are provided to demonstrate the theoretical results.

\vspace{0.2 cm}

\vspace{0.2 cm}
\end{abstract}
\section{Introduction}
The hull of a linear code, defined as the intersection
of the code and its dual, is an important algebraic
invariant in coding theory. The notion of the hull
was introduced by Assmus and Key \cite{assmus1990}
in connection with the classification of finite
projective planes. Over the years, hulls of linear codes have received considerable attention due to their theoretical
and computational significance. In
particular, the dimension of the hull influences
the computational complexity of several algorithms
developed for testing the permutation equivalence
of linear codes and determining their automorphism
groups \cite{leon1982,leon1981,petrank1997,sendrier2000}.
The efficiency of these algorithms generally
decreases as the hull dimension increases.
Furthermore, hulls provide a useful tool in the
construction of entanglement-assisted quantum
error-correcting codes
\cite{guenda2018,dougherty2024}.
The two extreme cases of hulls correspond to linear
complementary dual (LCD) codes and self-orthogonal
codes. In particular, LCD codes have found
applications in cryptographic systems for protection
against side-channel attacks and fault injection
attacks \cite{carlet2016}. These applications motivate
a systematic investigation of the algebraic
structure and dimensions of hulls.

Several contributions have been made to the study
of hulls of linear and cyclic codes over finite
fields. Sendrier \cite{sendrier1997} investigated
the distribution and average dimension of hulls
of linear codes over finite fields. Subsequently,
Skersys \cite{skersys2003} established a formula for
the average dimension of hulls of cyclic codes.
Sangwisut et al. \cite{sangwisut2015} characterized
the hull dimensions of cyclic and negacyclic codes
and obtained enumeration formulas for such codes
whose hulls have a prescribed dimension.
Jitman and Sangwisut \cite{jitman2018} further
investigated the average dimension of Hermitian
hulls of constacyclic codes over finite fields
of square order. More recently, Debnath et al.
\cite{debnath2023} examined the hulls of constacyclic
codes with respect to the Galois inner product
and enumerated codes with a prescribed Galois
hull dimension.

The development of coding theory over finite rings
has provided a broader algebraic framework for the
construction and characterization of error-correcting
codes. The discovery that several well-known
nonlinear binary codes, including Kerdock, Preparata,
and Delsarte--Goethals codes, can be realized as
Gray images of linear codes over $\mathbb{Z}_4$
has stimulated considerable interest in codes
over finite rings \cite{hammons1994}.
Although the theory of codes over finite rings
has developed substantially, the investigation of
their hulls has received comparatively less attention.
Jitman and Sangwisut \cite{jitman2020nonchain}
studied the dimensions and average dimensions of
hulls of cyclic codes over the finite non-chain
ring $\mathbb{F}_2+v\mathbb{F}_2$, where $v^2=v$.
Jitman et al. \cite{jitman2020hulls} investigated
the hulls of cyclic codes of odd length over
$\mathbb{Z}_4$, determined their possible
$2$-dimensions, and derived enumeration formulas
for codes whose hulls have a prescribed
$2$-dimension. They also established the average
$2$-dimension of hulls, together with its upper
and lower bounds. Talbi et al. \cite{talbi2022}
extended the study of hulls to cyclic serial
codes over finite chain rings. Subsequently,
Pathak \cite{pathak2024} investigated the hulls
of cyclic codes of oddly even length over
$\mathbb{Z}_4$.

Another important direction in coding theory is
the study of additive codes over mixed alphabets,
in which different coordinate blocks are defined
over different algebraic structures.
The study of $\mathbb{Z}_2\mathbb{Z}_4$-additive
codes originated in the work of Rif\`a and Pujol
\cite{rifa1997}. Their algebraic structure and
duality properties were subsequently investigated
by Borges et al. \cite{borges2010}.
Abualrub et al. \cite{abualrub2014} introduced
$\mathbb{Z}_2\mathbb{Z}_4$-additive cyclic codes
and described them through a polynomial module
representation. Later, Borges et al.
\cite{borges2016} characterized the generator
polynomials of these codes and their duals. In the context of hulls of codes with multiple
coordinate blocks, Gao et al. \cite{gao2023hulls}
investigated the algebraic structure of hulls
of binary double cyclic codes and established
enumeration formulas for codes with prescribed
hull dimensions. Subsequently, Li et al.
\cite{li2025hulls} characterized the hulls of
non-separable double cyclic codes over
$\mathbb{Z}_4$, determined their possible
$2$-dimensions, and derived enumeration formulas
for codes with hulls of a prescribed $2$-dimension.
They also investigated the average $2$-dimension
of these hulls and obtained a necessary condition
for such codes to be LCD. Recently, Shukla et al.
\cite{shukla2026hulls} studied the generator
polynomials and $2$-dimensions of hulls of
$\mathbb{Z}_2\mathbb{Z}_4$-additive cyclic codes.
They also obtained enumeration formulas and
investigated the average $2$-dimension of hulls
of non-separable codes.

Motivated by these developments, in this article,
we investigate the hulls of non-separable free
$\mathbb{F}_2RS$-cyclic codes, where
$R=\mathbb{F}_2+u\mathbb{F}_2$ with $u^2=0$ and
$S=\mathbb{F}_2+u\mathbb{F}_2+u^2\mathbb{F}_2$
with $u^3=0$ are finite commutative chain rings.
These codes involve three coordinate blocks
over $\mathbb{F}_2$, $R$, and $S$, respectively.
The interaction among these coordinate blocks,
particularly in the non-separable case, makes
the characterization of their hulls more involved.

The layout of this paper is as follows:
\begin{enumerate}
  \item \noindent\textbf{Section 2} introduces the basic notation,
defines $\mathbb{F}_2RS$-cyclic codes, and presents
the preliminary results required throughout the paper. 

\item \noindent\textbf{Section 3} presents the generator
polynomials of non-separable free $\mathbb{F}_2RS$-cyclic codes and their duals. Subsequently, we determine
the generator polynomials of their separable hulls.

\item \noindent\textbf{Section 4} discusses the factorizations
of $x^r-1$ over $\mathbb{F}_2$, $x^s-1$ over $R$, and
$x^t-1$ over $S$. Next, we determine the 
$2$-dimensions of separable  hulls and
establish enumeration formulas for non-separable
$\mathbb{F}_2RS$-cyclic codes whose hulls have
a prescribed $2$-dimension. We also provide examples to illustrate our results.

\item\noindent\textbf{Section 5} derives explicit formulas
for the average $2$-dimensions of separable hulls of non-separable
$\mathbb{F}_2RS$-cyclic codes, denoted by
$\mathcal{E}(r,s,t)$, along with
their corresponding upper and lower bounds.
We also illustrate the attainment of these bounds
for particular choices of $r,s,t$ and compare the
computed average $2$-dimensions with their
corresponding bounds in Table~\ref{tab:average-bounds}.

\item \noindent\textbf{Section 6}  concludes the paper and discusses possible directions for future research.
\end{enumerate}

\section{Preliminaries}
In this section, notations, definitions, and preliminary results are recalled that are required to study the hulls of $\mathbb{F}_2RS$-cyclic codes. For further details, see \cite{dinh2021f2rs}.

Throughout this work, let $\mathbb{F}_2$ denote the
finite field with two elements. A finite commutative
ring is called a chain ring if its ideals are linearly
ordered by inclusion. Let
$R=\mathbb{F}_2+u\mathbb{F}_2$ with $u^2=0$ and
$S=\mathbb{F}_2+u\mathbb{F}_2+u^2\mathbb{F}_2$
with $u^3=0$ be two finite commutative chain rings.
The ideals of $R$ and $S$ are ordered as follows:
$\{0\}\subsetneq\langle u\rangle\subsetneq R$
and $\{0\}\subsetneq\langle u^2\rangle
\subsetneq\langle u\rangle\subsetneq S.$ 

\begin{definition}
A non-empty subset ${C}$ of
$\mathbb{F}_2^r\times R^s\times S^t$ is called an
$\mathbb{F}_2RS$-linear code of length $r+s+t$
if ${C}$ is an $S$-submodule of
$\mathbb{F}_2^r\times R^s\times S^t$.
The elements of ${C}$ are called codewords.
\end{definition}

Suppose ${C}$ is an $\mathbb{F}_2RS$-linear
code. Then there exists a module isomorphism
between ${C}$ and
$\mathbb{F}_2^\alpha\times R^\beta\times S^\gamma$,
where $\alpha,\beta,$ and $\gamma$ are non-negative
integers. The order of ${C}$ is given by
$|{C}|=2^\alpha4^\beta8^\gamma
=2^{\alpha+2\beta+3\gamma}$.
Consequently, the $2$-dimension of ${C}$ is
given by
$\dim_2({C})=\alpha+2\beta+3\gamma$.

Let $X$, $Y$, and $Z$ denote the sets of
coordinate positions corresponding to
$\mathbb{F}_2$, $R$, and $S$, respectively,
where $|X|=r$, $|Y|=s$, and $|Z|=t$.
We denote by $C_X$, $C_Y$, and $C_Z$ the
punctured codes obtained from $C$ by retaining
only the coordinates belonging to $X$, $Y$,
and $Z$, respectively. Equivalently,
\[
C_X=\pi_r(C),\qquad
C_Y=\pi_s(C),\qquad
C_Z=\pi_t(C),
\]
where $\pi_r$, $\pi_s$, and $\pi_t$ are the
natural projection maps onto
$\mathbb{F}_2^r$, $R^s$, and $S^t$,
respectively.
An $\mathbb{F}_2RS$-linear code $C$ is said
to be separable if $C=C_X\times C_Y\times C_Z.$
Otherwise, $C$ is called non-separable.

\begin{definition}[\cite{dinh2021f2rs}, Definition $2.9$]
An $\mathbb{F}_2RS$-linear code $C$ of length
$r+s+t$ is called an $\mathbb{F}_2RS$-cyclic code if it is invariant under the
simultaneous cyclic shift of its three coordinate
blocks. More precisely, if
\[
\mathbf{c}=
(a_0,a_1,\ldots,a_{r-1}\mid
b_0,b_1,\ldots,b_{s-1}\mid
c_0,c_1,\ldots,c_{t-1})\in C,
\]
then
\[
\rho(\mathbf{c})=
(a_{r-1},a_0,\ldots,a_{r-2}\mid
b_{s-1},b_0,\ldots,b_{s-2}\mid
c_{t-1},c_0,\ldots,c_{t-2})\in C.
\]
\end{definition}
For any two elements
\[
\mathbf{a}=
(a_0,\ldots,a_{r-1}\mid
b_0,\ldots,b_{s-1}\mid
c_0,\ldots,c_{t-1})
\]
and
\[
\mathbf{b}=
(a'_0,\ldots,a'_{r-1}\mid
b'_0,\ldots,b'_{s-1}\mid
c'_0,\ldots,c'_{t-1})
\]
of $\mathbb{F}_2^r\times R^s\times S^t$,
the inner product is defined as
\cite{dinh2021f2rs}
\[
\mathbf{a}\cdot\mathbf{b}
=
u^2\sum_{i=0}^{r-1}a_i a'_i
+u\sum_{j=0}^{s-1}b_j b'_j
+\sum_{\ell=0}^{t-1}c_\ell c'_\ell
\in S.
\]
With respect to the above inner product, the
dual of an $\mathbb{F}_2RS$-linear code $C$
is defined by
\[
C^\perp=
\left\{
\mathbf{a}\in\mathbb{F}_2^r\times R^s\times S^t
\mid
\mathbf{a}\cdot\mathbf{b}=0
\text{ for all }\mathbf{b}\in C
\right\}.
\]
It follows from
\cite[Lemma~2.10]{dinh2021f2rs} that the dual
of an $\mathbb{F}_2RS$-cyclic code
is again an $\mathbb{F}_2RS$-cyclic
code of the same length.

The hull of an $\mathbb{F}_2RS$-additive code
$C$ is defined as the intersection of $C$
and its dual, that is,
\[
\operatorname{Hull}(C)=C\cap C^\perp.
\]
In particular, $C$ is called a linear
complementary dual (LCD) code if
$\operatorname{Hull}(C)=\{0\}$, and it is
called self-orthogonal if
$\operatorname{Hull}(C)=C$.

\begin{definition}
For a monic polynomial $g(x)=\sum_{i=0}^{k}a_i x^i$ over
$\mathbb{F}_2$, $R$, or $S$, with $a_0$ a unit in the
corresponding coefficient ring, define
\[
\begin{aligned}
g^*(x)
&=x^k g(x^{-1})
 =\sum_{i=0}^{k}a_{k-i}x^i,\quad
g^{\#}(x)
=a_0^{-1}g^*(x)
 =\sum_{i=0}^{k}(a_0^{-1}a_{k-i})x^i.
\end{aligned}
\]
The polynomial $g(x)$ is called self-reciprocal if
$g^\#(x)=g(x)$. Otherwise, $g(x)$ and $g^\#(x)$ form a
reciprocal pair.
\end{definition}
For $g(x)\in\mathbb{F}_2[x]$ with $g(0)\neq0$, we have
$a_0=1$, and hence $g^\#(x)=g^*(x)$.

Let
\[
S_{r,s,t}
=
\frac{\mathbb{F}_2[x]}{\langle x^r-1\rangle}
\times
\frac{R[x]}{\langle x^s-1\rangle}
\times
\frac{S[x]}{\langle x^t-1\rangle}.
\]
Every element of $\mathbb{F}_2^r\times R^s\times S^t$
can be identified with a triple of polynomials
in $S_{r,s,t}$ through the correspondence
\begin{align*}
&(a_0,\ldots,a_{r-1}\mid
b_0,\ldots,b_{s-1}\mid
c_0,\ldots,c_{t-1})\longmapsto
\left(
\sum_{i=0}^{r-1}a_ix^i
\,\Bigm|\,
\sum_{j=0}^{s-1}b_jx^j
\,\Bigm|\,
\sum_{\ell=0}^{t-1}c_\ell x^\ell
\right)=(a(x)\mid b(x)\mid c(x)),
\end{align*}
where
\[
a(x)\in\frac{\mathbb{F}_2[x]}{\langle x^r-1\rangle},
\quad
b(x)\in\frac{R[x]}{\langle x^s-1\rangle},
\quad
c(x)\in\frac{S[x]}{\langle x^t-1\rangle}.
\]
This correspondence is referred to as polynomial
identification.
The ring homomorphisms $\eta:S\to\mathbb{F}_2$
and $\tau:S\to R$ can be extended coefficientwise
to polynomial rings as
\[
\eta:S[x]\longrightarrow\mathbb{F}_2[x]
\quad\text{and}\quad
\tau:S[x]\longrightarrow R[x].
\]
For any polynomial $f(x)=\sum_{i=0}^{n}f_ix^i
\in S[x]$, where $f_i=a_i+ub_i+u^2c_i$ and
$a_i,b_i,c_i\in\mathbb{F}_2$, we define
\[
\eta(f(x))
=\sum_{i=0}^{n}\eta(f_i)x^i
=\sum_{i=0}^{n}a_ix^i\quad \text{and}\quad
\tau(f(x))
=\sum_{i=0}^{n}\tau(f_i)x^i
=\sum_{i=0}^{n}(a_i+ub_i)x^i.
\]
For convenience, we use the same notations $\eta$
and $\tau$ for their extensions to polynomial rings.
 We define
the scalar multiplication
\[
\star:S[x]\times S_{r,s,t}\longrightarrow S_{r,s,t}
\]
by
\[
g(x)\star(a(x)\mid b(x)\mid c(x))
=
(\eta(g(x))a(x)\mid
\tau(g(x))b(x)\mid g(x)c(x)),
\]
where the three components are taken modulo
$x^r-1$, $x^s-1$, and $x^t-1$, respectively.

It is easy to verify that under the usual componentwise addition and
the scalar multiplication $\star$, the set
$S_{r,s,t}$ forms an $S[x]$-module.
Consequently, an $\mathbb{F}_2RS$-linear
code $C$ is cyclic if and only if its polynomial
representation is an $S[x]$-submodule of
$S_{r,s,t}$
\cite[Lemma~2.11 and Theorem~2.12]{dinh2021f2rs}.

For any two polynomials $a(x)$ and $b(x)$,
we denote their greatest common divisor and
least common multiple by $\gcd(a(x),b(x))$
and $\operatorname{lcm}(a(x),b(x))$,
respectively, whenever they exist.

\begin{definition}[\cite{dinh2021f2rs}, Definition $6.4$]\label{def:bullet-map}
Let $v(x)=(v_1(x)\mid v_2(x)\mid v_3(x))$
and $w(x)=(w_1(x)\mid w_2(x)\mid w_3(x))$
be two elements of $S_{r,s,t}$. Define the map $\bullet:S_{r,s,t}\times S_{r,s,t}
\longrightarrow
\frac{S[x]}{\langle x^k-1\rangle}$
by
\[
\begin{aligned}
v(x)\bullet w(x)
={}&
u^2v_1(x)\,
\theta_{\frac{k}{r}}(x^r)\,
x^{\,k-1-\deg(w_1(x))}\,
w_1^*(x)
\\
&+
uv_2(x)\,
\theta_{\frac{k}{s}}(x^s)\,
x^{\,k-1-\deg(w_2(x))}\,
w_2^*(x)
\\
&+
v_3(x)\,
\theta_{\frac{k}{t}}(x^t)\,
x^{\,k-1-\deg(w_3(x))}\,
w_3^*(x),
\end{aligned}
\]
where $k=\operatorname{lcm}(r,s,t)$
and $\theta_m(x)=1+x+\cdots+x^{m-1}.$
The map $\bullet$ is a bilinear map between $S[x]$-modules.
For convenience, we write $\bullet(v(x),w(x))
=
v(x)\bullet w(x).$

\end{definition}

This map provides a polynomial characterization of
orthogonality and will be used to determine
the generator polynomials of the duals and
hulls of non-separable $\mathbb{F}_2RS$-cyclic codes. An $S$-module is called free if it has a basis over $S$.

Following \cite[Section 5]{dinh2021f2rs}, let
$C=\left\langle
(G_1(x)\mid 0\mid 0),\,
(l(x)\mid G_2(x)\mid 0),\,
(l_1(x)\mid l_2(x)\mid F(x))
\right\rangle$
be an $\mathbb{F}_2RS$-cyclic code of length
$r+s+t$, where $G_1(x)=g_0(x)$,
$G_2(x)=g_1(x)+ug_2(x)$, and
$F(x)=f_0(x)+uf_1(x)+u^2f_2(x)$.
We adopt the terminology of free $\mathbb{F}_2RS$-cyclic codes for those codes satisfying
$G_1(x)\mid(x^r-1)$, $G_2(x)\mid(x^s-1)$, and
$F(x)\mid(x^t-1)$.

We now recall some results that will be useful in
establishing our main results.

\begin{lemma} [\cite{dinh2021f2rs}, Lemma $3.2$]
Let $C=
\left\langle
(G_1(x)\mid 0\mid 0),\,
(l(x)\mid G_2(x)\mid 0),\,
(l_1(x)\mid l_2(x)\mid F(x))
\right\rangle$
be an $\mathbb{F}_2RS$-cyclic code. Then the polynomials
$l(x)$, $l_1(x)$ and $l_2(x)$ can be chosen such that
$\deg l(x)<\deg G_1(x),$ $\deg l_1(x)<\deg G_1(x),$ and $\deg l_2(x)<\deg G_2(x).$ 

\end{lemma}
The proof of the following result follows along the
same lines as that of Lemma~$3.3$ in \cite{dinh2021f2rs}.
\begin{lemma} \label{lem:reduction-divide}
Let $C=
\left\langle
(G_1(x)\mid 0\mid 0),\,
(l(x)\mid G_2(x)\mid 0),\,
(l_1(x)\mid l_2(x)\mid F(x))
\right\rangle$
be an $\mathbb{F}_2RS$-cyclic code, where $G_1(x)=g_0(x),$
$G_2(x)=g_1(x)+u g_2(x)$
and $F(x)=f_0(x)+u f_1(x)+u^2f_2(x).$
Then the following conditions hold:
\begin{enumerate}
    \item $G_1(x)\mid
    \left(
    \dfrac{x^s-1}{G_2(x)}
    \right)l(x)
    .$

    \item $G_2(x)\mid
     \left(\dfrac{x^t-1}{F(x)}\right)l_2(x).$

    \item $G_1(x)\mid
    \left(
    k_1(x)l(x)
    -
    \dfrac{x^t-1}{F(x)}\,l_1(x)
    \right)
    \mod{u},$
   where $f_2(x)\neq 0$ and $k_1(x)$ satisfies
$k_1(x)G_2(x)=\frac{x^t-1}{f_2(x)}\,l_2(x).$
\end{enumerate}
\end{lemma}
\begin{lemma}[\cite{dinh2021f2rs}, Corollary $3.5$, $3.6$]\label{lem:reduction-gcd}
The following statements hold:
\begin{enumerate}
    \item If $\gcd\left(
    G_1(x),
    \frac{x^s-1}{G_2(x)}
    \right)=1,$
    then $l(x)=0.$

    \item If $\gcd\left(
    G_2(x),
    \frac{x^t-1}{F(x)}
    \right)=1,$
    then $l_2(x)=0.$
\end{enumerate}
\end{lemma}

\begin{lemma} [\cite{dinh2021f2rs}, Lemma $6.5$]\label{lem:bullet-orthogonality}
Let $v$ and $w$ be two elements of $\mathbb{F}_2^r\times R^s\times S^t,$
with associated polynomials $v(x)=(v_1(x)\mid v_2(x)\mid v_3(x))$
and $w(x)=(w_1(x)\mid w_2(x)\mid w_3(x)).$
Then $v$ is orthogonal to $w$ and all its cyclic shifts if and only if $v(x)\bullet w(x)
\equiv 0
\pmod{x^k-1}.$
\end{lemma}
\begin{theorem}[\cite{dinh2021f2rs}, Theorem $6.17$]\label{thm:general-dual}
Let $C=
\langle
(G_1(x)\mid 0\mid 0),\,
(l(x)\mid G_2(x)\mid 0),\,
(l_1(x)\mid l_2(x)\mid F(x))
\rangle$
be a non-separable free $\mathbb{F}_2RS$-cyclic code of length $(r,s,t)$, and let $C^\perp=
\langle
(\widehat{G}_1(x)\mid 0\mid 0),\,
(\widehat{l}(x)\mid \widehat{G}_2(x)\mid 0),\,
(\widehat{l}_1(x)\mid \widehat{l}_2(x)\mid \widehat{F}(x))
\rangle .$
Then the following conditions hold:
\begin{enumerate}
    \item $\widehat{G}_1(x)
    =
    \dfrac{x^r-1}
    {\gcd(G_1(x),l(x),l_1(x))^*}.$

    \item $\widehat{G}_2(x)
    =
    \dfrac{x^s-1}
    {\gcd(G_2(x),l_2(x))^*}.$

    \item $\widehat{F}(x)
    =
    \mu_3(x)
    \dfrac{
    (x^t-1)\,
    \gcd(G_2(x),l_2(x))^*
    }
    {
    (G_1(x)G_2(x)F(x))^*
    },$
    for some $\mu_3(x)\in S[x]$.

    \item
$\widehat{l}(x)
    =
    \lambda(x)
    \dfrac{x^r-1}{G_1^*(x)},$
    where $\lambda(x)\in\mathbb{F}_2[x]$ and
    $\deg\lambda(x)
    \leq
    \deg G_1(x)
    -
    \deg\gcd\bigl(G_1(x),l(x),l_1(x)\bigr).$

    \item $\widehat{l}_1(x)
    =
    \lambda_1(x)
    \dfrac{x^r-1}{G_1^*(x)},$
    where $\lambda_1(x)\in\mathbb{F}_2[x]$ and
    $\deg\lambda_1(x)
    \leq
    \deg G_1(x)
    -
    \deg\gcd(G_1(x),l_1(x)).$

    \item $\widehat{l}_2(x)
    =
    \lambda_2(x)
    \dfrac{
    (x^s-1)\,
    \gcd(G_1(x),l(x))^*
    }
    {
    (G_1(x)G_2(x))^*
    },$
    where $\lambda_2(x)\in R[x]$ and
    $\deg\lambda_2(x)
    \leq
    \deg\bigl(G_1(x)G_2(x)\bigr)
    -\deg\gcd\bigl(G_2(x),l_2(x)\bigr)
    -\deg\gcd\bigl(G_1(x),l(x)\bigr).$
\end{enumerate}
\end{theorem}

\begin{theorem} [\cite{gao2023hulls}, Theorem $2.1$] \label{thm:lcm}
Let $C_1=\langle g_1(x)\rangle$ and
$C_2=\langle g_2(x)\rangle$ be two cyclic codes of
length $n$ over $\mathbb{Z}_2$, where
$g_1(x)$ and $g_2(x)$ are the generator
polynomials of $C_1$ and $C_2$, respectively.
Then the generator polynomial of $C_1\cap C_2$
is $\operatorname{lcm}(g_1(x),g_2(x))$.
\end{theorem}

For the remainder of the paper, we assume that $C$ is a
non-separable free $\mathbb{F}_2RS$-cyclic code
of length $r+s+t$, where $r$, $s$, and $t$ are pairwise
coprime odd positive integers.

\section{Hulls of non-separable free \texorpdfstring{$\mathbb{F}_2RS$}{F2RS}-cyclic codes}
In this section, we study the hulls of
non-separable free $\mathbb{F}_2RS$-cyclic
codes. For this, we first establish the generator
representations of these codes and their duals.
We then discuss their separable
hulls, followed by a characterization of linear complementary dual (LCD).

We begin by establishing the generator representations
of non-separable free $\mathbb{F}_2RS$-cyclic codes
under certain conditions on the polynomials
$\ell(x)$, $\ell_1(x)$, and $\ell_2(x)$. 
\begin{theorem}\label{thm:generator}
Let $C$ be a non-separable free $\mathbb{F}_2RS$-cyclic code, where $r,s,t$ are pairwise coprime odd positive
integers. Suppose that
\[
C=\left\langle
  (G_1(x)\mid 0\mid 0),\,
  (l(x)\mid G_2(x)\mid 0),\,
  (l_1(x)\mid l_2(x)\mid F(x))
\right\rangle.
\]
\begin{enumerate}
  \item If $l(x)\neq 0$, $l_1(x)\neq 0$, and $l_2(x)=0$,
  then $C$ has the following representation, denoted by $C_1$:
  \[
  C_1=\left\langle
  \begin{aligned}
    &((x-1)\eta_1(x)\mid 0\mid 0),\,
    (\eta_1(x)\mid G_2(x)\mid 0),\,
    (\eta_1(x)\mid 0\mid F(x))
  \end{aligned}
  \right\rangle,
  \]
  where $x-1\nmid \eta_1(x)\mid(x^r-1)$,
  $x-1\nmid G_2(x)\mid(x^s-1)$, and
  $x-1\nmid F(x)\mid(x^t-1)$.

  \item If $l(x)=0$, $l_1(x)\neq 0$, and $l_2(x)\neq 0$,
  then $C$ has the following representation, denoted by $C_2$:
  \[
  C_2=\left\langle
  \begin{aligned}
    &((x-1)\eta_1(x)\mid 0\mid 0),\,
    (0\mid (x-1)\eta_2(x)\mid 0),\,
    (\eta_1(x)\mid q_2(x)\eta_2(x)\mid F(x))
  \end{aligned}
  \right\rangle,
  \]
  where $q_2(x)\in\{1,u,1+u\}$,
  $x-1\nmid\eta_1(x)\mid(x^r-1)$,
  $x-1\nmid\eta_2(x)\mid(x^s-1)$, and
  $x-1\nmid F(x)\mid(x^t-1)$.

  \item If $l(x)\neq 0$, $l_1(x)=0$, and $l_2(x)=0$,
  then $C$ has the following representation, denoted by $C_3$:
  \[
  C_3=\left\langle
  \begin{aligned}
    &((x-1)\eta_1(x)\mid 0\mid 0),\,
    (\eta_1(x)\mid G_2(x)\mid 0),\,
    (0\mid 0\mid F(x))
  \end{aligned}
  \right\rangle,
  \]
  where $x-1\nmid\eta_1(x)\mid(x^r-1)$,
  $x-1\nmid G_2(x)\mid(x^s-1)$, and
  $F(x)\mid(x^t-1)$.

  \item If $l(x)=0$, $l_1(x)\neq 0$, and $l_2(x)=0$,
  then $C$ has the following representation, denoted by $C_4$:
  \[
  C_4=\left\langle
  \begin{aligned}
    &((x-1)\eta_1(x)\mid 0\mid 0),\,
    (0\mid G_2(x)\mid 0),\,
    (\eta_1(x)\mid 0\mid F(x))
  \end{aligned}
  \right\rangle,
  \]
  where $x-1\nmid\eta_1(x)\mid(x^r-1)$,
  $G_2(x)\mid(x^s-1)$, and
  $x-1\nmid F(x)\mid(x^t-1)$.

  \item If $l(x)=0$, $l_1(x)=0$, and $l_2(x)\neq 0$,
  then $C$ has the following representation, denoted by $C_5$:
  \[
  C_5=\left\langle
  \begin{aligned}
    &(G_1(x)\mid 0\mid 0),\,
    (0\mid (x-1)\eta_2(x)\mid 0),\,
    (0\mid q_2(x)\eta_2(x)\mid F(x))
  \end{aligned}
  \right\rangle,
  \]
  where $q_2(x)\in\{1,u,1+u\}$,
  $G_1(x)\mid(x^r-1)$,
  $x-1\nmid\eta_2(x)\mid(x^s-1)$, and
  $x-1\nmid F(x)\mid(x^t-1)$.
\end{enumerate}
\end{theorem}

\begin{proof}
\begin{enumerate}

    \item Since $l(x)\neq0$ and by Lemma~\ref{lem:reduction-gcd}, we have
$\gcd\left(
G_1(x),\frac{x^s-1}{G_2(x)}
\right)\neq1.$
Also, $r,s$  are coprime, 
so $x-1$ is the only common factor of $x^r-1$ and $x^s-1$. Note that if $x-1\nmid G_1(x)$ then $\gcd\left(
G_1(x),\frac{x^s-1}{G_2(x)}
\right)=1.$ It follows that $x-1\mid G_1(x)$ and $x-1\mid\frac{x^s-1}{G_2(x)}$ which also implies $x-1\nmid G_2(x).$  Thus, we  can write
\[
G_1(x)=(x-1)\eta_1(x),
\qquad
\frac{x^s-1}{G_2(x)}
=(x-1)\eta_1'(x),
\]
where $\gcd(\eta_1(x),\eta_1'(x))=1$ and $x-1\nmid\eta_1(x).$
By Lemma \ref{lem:reduction-divide},
we have $\eta_1(x)\mid l(x).$
Therefore, $l(x)=q_1(x)\eta_1(x)$
for some $q_1(x)\in\mathbb F_2[x]$. Since
$\deg l(x)<\deg G_1(x)
=\deg\eta_1(x)+1,$
we have $\deg q_1(x)<1$. As $l(x)\neq0$, it follows that $q_1(x)=1$.
Thus, $l(x)=\eta_1(x).$ Since $l_2(x)=0$, by Lemma \ref{lem:reduction-divide}, we have $\eta_1(x)\mid
\left(
\frac{x^t-1}{F(x)}\right)\,l_1(x)
.$
Since $\eta_1(x)\mid x^r-1$ and $\frac{x^t-1}{F(x)}\mid x^t-1,$
any common divisor of $\eta_1(x)$ and $\frac{x^t-1}{F(x)}$ must divide
$x-1.$
But $x-1\nmid\eta_1(x),$
and hence $\gcd\left(
\eta_1(x),
\frac{x^t-1}{F(x)}
\right)=1.$
Thus, $\eta_1(x)\mid l_1(x).$ Since $\deg l_1(x)<\deg G_1(x)
,$ $l_1(x)=\eta_1(x).$ Therefore,
\[C_1=
\left\langle
((x-1)\eta_1(x)\mid0\mid0),\,
(\eta_1(x)\mid G_2(x)\mid0),\,
(\eta_1(x)\mid0\mid F(x))
\right\rangle .\]
Moreover, since $l_2(x)=0$, we have $\frac{x^t-1}{F(x)}(l_1(x)\mid 0\mid F(x))
=\left(\frac{x^t-1}{F(x)}l_1(x)\mid 0\mid 0\right)
\in C.$
By the canonical generator structure, it follows that
$G_1(x)\mid\frac{x^t-1}{F(x)}l_1(x).$
Since $G_1(x)=(x-1)\eta_1(x)$ and $l_1(x)=\eta_1(x)$,
we obtain $x-1\mid \frac{x^t-1}{F(x)}$.
As $t$ is odd, $x^t-1$ has no repeated factors,
and hence $x-1\nmid F(x)$.
\item Since $l_2(x)\neq 0$ and by Lemma~\ref{lem:reduction-gcd}, we have
$\gcd\left(
G_2(x),\frac{x^t-1}{F(x)}
\right)\neq1.$
Since $s$, $t$ are coprime, $x-1$ is the only common factor of
$x^s-1$ and $x^t-1$. Hence, $x-1\mid G_2(x)$ and $x-1\mid\frac{x^t-1}{F(x)}$
which implies that $x-1\nmid F(x).$
Thus, we may write
\[
G_2(x)=(x-1)\eta_2(x),
\quad
\frac{x^t-1}{F(x)}
=(x-1)\eta_2'(x),
\]
where $\gcd(\eta_2(x),\eta_2'(x))=1$ and $x-1\nmid\eta_2(x).$
By Lemma~\ref{lem:reduction-divide},
 $\eta_2(x)\mid l_2(x).$
Thus, $l_2(x)=q_2(x)\eta_2(x)$
for some $q_2(x)\in R[x]$.
Since $\deg l_2(x)<\deg G_2(x)
=\deg\eta_2(x)+1,$
we obtain $\deg q_2(x)<1.$
Since $q_2(x)$ is a nonzero constant polynomial over $R$,
we have $q_2(x)\in\{1,u,1+u\}$. Consequently,
$l_2(x)\in
\{\eta_2(x),\,u\eta_2(x),\,(1+u)\eta_2(x)\}.$
 Since $l(x)=0$, by
Lemma~\ref{lem:reduction-divide}, $G_1(x)\mid
\frac{x^t-1}{F(x)}\,l_1(x).$
If $\gcd\left(
G_1(x),\frac{x^t-1}{F(x)}
\right)=1,$ then $G_1(x)\mid l_1(x)$ which is a contradiction. Therefore,  $\gcd\left(
G_1(x),\frac{x^t-1}{F(x)}
\right)\neq 1.$
Since $r$ and $t$ are coprime, $x-1$ is the only common factor of
$x^r-1$ and $x^t-1$. Hence, $x-1\mid G_1(x).$
Thus, we may write
$G_1(x)=(x-1)\eta_1(x),$ $\frac{x^t-1}{F(x)}
=(x-1)\eta_2'(x)$ where $x-1\nmid\eta_1(x),$ and  $\gcd(\eta_1(x),\eta_2'(x))=1.$ $(x-1)\eta_1(x)
\mid
(x-1)\eta_2'(x)l_1(x),$
and hence $\eta_1(x)\mid l_1(x).$ Since $\deg l_1(x)<\deg G_1(x),$
we obtain $l_1(x)=\eta_1(x).$
Therefore,
\[
C_2=
\left\langle
((x-1)\eta_1(x)\mid0\mid0),\,
(0\mid(x-1)\eta_2(x)\mid0),\,
(\eta_1(x)\mid q_2(x)\eta_2(x)\mid F(x))
\right\rangle,
\]
where $q_2(x)\in\{1,u,1+u\}$.
\item Since $l(x)\neq 0$, proceeding as in part (1),
we obtain
$G_1(x)=(x-1)\eta_1(x),$ $l(x)=\eta_1(x),$
where $x-1\nmid\eta_1(x)$ and $x-1\nmid G_2(x)$.
Since $l_1(x)=l_2(x)=0$, it follows that
\[
C_3=
\left\langle
((x-1)\eta_1(x)\mid 0\mid 0),\,
(\eta_1(x)\mid G_2(x)\mid 0),\,
(0\mid 0\mid F(x))
\right\rangle.
\]

\item Since $l(x)=0$ and $l_1(x)\neq 0$, proceeding
as in the latter part of (2), we obtain
$G_1(x)=(x-1)\eta_1(x),$ $l_1(x)=\eta_1(x),$
where $x-1\nmid\eta_1(x)$ and $x-1\nmid F(x)$.
Since $l_2(x)=0$, we have
\[
C_4=
\left\langle
((x-1)\eta_1(x)\mid 0\mid 0),\,
(0\mid G_2(x)\mid 0),\,
(\eta_1(x)\mid 0\mid F(x))
\right\rangle.
\]

\item Since $l_2(x)\neq 0$, proceeding as in the
first part of (2), we obtain $G_2(x)=(x-1)\eta_2(x),$ $l_2(x)=q_2(x)\eta_2(x),$
where $q_2(x)\in\{1,u,1+u\}$,
$x-1\nmid\eta_2(x)$, and $x-1\nmid F(x)$.
Since $l(x)=l_1(x)=0$, we obtain
\[
C_5=
\left\langle
(G_1(x)\mid 0\mid 0),\,
(0\mid (x-1)\eta_2(x)\mid 0),\,
(0\mid q_2(x)\eta_2(x)\mid F(x))
\right\rangle.
\]
\end{enumerate}
\end{proof}

\begin{remark}
From the above proof, if we take $l(x)\neq 0$, then we get
$x-1\mid \frac{x^s-1}{G_2(x)}$, and if
$l_2(x)\neq 0$, then we get $x-1\mid G_2(x)$.
Since $s$ is odd, $x^s-1$ has no repeated factors.
Thus, assuming that both $l(x)$ and $l_2(x)$ are
non-zero leads to a contradiction, as $x-1$ cannot
divide both $G_2(x)$ and $\frac{x^s-1}{G_2(x)}$ simultaneously.
Hence, $l(x)$ and $l_2(x)$ cannot be non-zero together.
\end{remark}

After establishing the generator polynomials of
non-separable free $\mathbb{F}_2RS$-cyclic code,
we now determine the generator polynomials of their
dual codes in the following theorem.
\begin{theorem}\label{thm:dual-case1}
Let $C_1,C_2,C_3,C_4$, and $C_5$ be the non-separable
free $\mathbb{F}_2RS$-cyclic codes described in
Theorem~\ref{thm:generator}.
Then their dual codes are given as follows:
\begin{enumerate}

\item If $C_1=\left\langle
((x-1)\eta_1(x)\mid0\mid0),\,
(\eta_1(x)\mid G_2(x)\mid0),\,
(\eta_1(x)\mid0\mid F(x))
\right\rangle,$
then its dual is given by
\[
C_1^\perp=\left\langle
\begin{aligned}
&\left(
\frac{x^r-1}{\eta_1^*(x)}
\,\Bigm|\,0\,\Bigm|\,0
\right),
\left(
\lambda(x)\frac{x^r-1}{(x-1)\eta_1^*(x)}
\,\Bigm|\,
\frac{x^s-1}{G_2^*(x)}
\,\Bigm|\,0
\right),\\
&\left(
\lambda_1(x)\frac{x^r-1}{(x-1)\eta_1^*(x)}
\,\Bigm|\,
\lambda_2(x)\frac{x^s-1}{(x-1)G_2^*(x)}
\,\Bigm|\,
h(x)\frac{x^t-1}{(x-1)F^*(x)}
\right)
\end{aligned}
\right\rangle,
\]
where $\lambda(x)\in\{0,x-1\}$,
$\lambda_1(x)\in\mathbb F_2[x]$,
$\lambda_2(x)\in R[x]$, and $h(x)\in S[x]$
satisfying
\[
u^2\lambda_1(x)+u\lambda_2(x)\equiv0\pmod{x-1},
\qquad
u^2\lambda_1(x)+h(x)\equiv0\pmod{x-1}.
\]

\item If $C_2=\left\langle
((x-1)\eta_1(x)\mid0\mid0),\,
(0\mid(x-1)\eta_2(x)\mid0),\,
(\eta_1(x)\mid q_2(x)\eta_2(x)\mid F(x))
\right\rangle,$
then its dual is given by
\[
C_2^\perp=\left\langle
\begin{aligned}
&\left(
\frac{x^r-1}{\eta_1^*(x)}
\,\Bigm|\,0\,\Bigm|\,0
\right),
\left(
\lambda(x)\frac{x^r-1}{(x-1)\eta_1^*(x)}
\,\Bigm|\,
\frac{x^s-1}{\eta_2^*(x)}
\,\Bigm|\,0
\right),\\
&\left(
\lambda_1(x)\frac{x^r-1}{(x-1)\eta_1^*(x)}
\,\Bigm|\,
\lambda_2(x)\frac{x^s-1}{(x-1)\eta_2^*(x)}
\,\Bigm|\,
h(x)\frac{x^t-1}{(x-1)F^*(x)}
\right)
\end{aligned}
\right\rangle,
\]
where $\lambda(x)\in\{0,x-1\}$,
$\lambda_1(x)\in\mathbb F_2[x]$,
$\lambda_2(x)\in R[x]$, and $h(x)\in S[x]$
satisfying
\[
u^2\lambda_1(x)+u\lambda_2(x)q_2(x)+h(x)
\equiv0\pmod{x-1}.
\]

\item If $C_3=\left\langle
((x-1)\eta_1(x)\mid0\mid0),\,
(\eta_1(x)\mid G_2(x)\mid0),\,
(0\mid0\mid F(x))
\right\rangle,$
then its dual is given by
\[
C_3^\perp=\left\langle
\begin{aligned}
&\left(
\frac{x^r-1}{\eta_1^*(x)}
\,\Bigm|\,0\,\Bigm|\,0
\right),
\left(
\lambda_1(x)\frac{x^r-1}{(x-1)\eta_1^*(x)}
\,\Bigm|\,
\lambda_2(x)\frac{x^s-1}{(x-1)G_2^*(x)}
\,\Bigm|\,0
\right),\\
&\left(
0\,\Bigm|\,0\,\Bigm|\,
h(x)\frac{x^t-1}{F^*(x)}
\right)
\end{aligned}
\right\rangle,
\]
where $\lambda_1(x)\in\mathbb F_2[x]$,
$\lambda_2(x)\in R[x]$, and $h(x)\in S[x]$
satisfying
$u^2\lambda_1(x)+u\lambda_2(x)
\equiv0\pmod{x-1}.$

\item If $C_4=\left\langle
((x-1)\eta_1(x)\mid0\mid0),\,
(0\mid G_2(x)\mid0),\,
(\eta_1(x)\mid0\mid F(x))
\right\rangle,$
then its dual is given by
\[
C_4^\perp=\left\langle
\begin{aligned}
&\left(
\frac{x^r-1}{\eta_1^*(x)}
\,\Bigm|\,0\,\Bigm|\,0
\right),
\left(
0\,\Bigm|\,
\frac{x^s-1}{G_2^*(x)}
\,\Bigm|\,0
\right),\\
&\left(
\lambda_1(x)\frac{x^r-1}{(x-1)\eta_1^*(x)}
\,\Bigm|\,0\,\Bigm|\,
h(x)\frac{x^t-1}{(x-1)F^*(x)}
\right)
\end{aligned}
\right\rangle,
\]
where $\lambda_1(x)\in\mathbb F_2[x]$ and
$h(x)\in S[x]$ satisfying
$u^2\lambda_1(x)+h(x)\equiv0\pmod{x-1}.$

\item If $C_5=\left\langle
(G_1(x)\mid0\mid0),\,
(0\mid(x-1)\eta_2(x)\mid0),\,
(0\mid q_2(x)\eta_2(x)\mid F(x))
\right\rangle,$
then its dual is given by
\[
C_5^\perp=\left\langle
\begin{aligned}
&\left(
\frac{x^r-1}{G_1^*(x)}
\,\Bigm|\,0\,\Bigm|\,0
\right),
\left(
0\,\Bigm|\,
\frac{x^s-1}{\eta_2^*(x)}
\,\Bigm|\,0
\right),\\
&\left(
0\,\Bigm|\,
\lambda_2(x)\frac{x^s-1}{(x-1)\eta_2^*(x)}
\,\Bigm|\,
h(x)\frac{x^t-1}{(x-1)F^*(x)}
\right)
\end{aligned}
\right\rangle,
\]
where $\lambda_2(x)\in R[x]$,
$h(x)\in S[x]$, and $q_2(x)\in\{1,u,1+u\}$
satisfying $u\lambda_2(x)q_2(x)+h(x)
\equiv0\pmod{x-1}.$

\end{enumerate}

\end{theorem}
\begin{proof}
By Theorem~\ref{thm:general-dual}, we have
\[
\widehat G_1(x)=\frac{x^r-1}{\eta_1^*(x)},
\qquad
\widehat G_2(x)=\frac{x^s-1}{G_2^*(x)},
\]
and
\[
\begin{aligned}
\widehat l(x)
  =\lambda(x)\frac{x^r-1}{G_1^*(x)},
\quad
\widehat l_1(x)
  =\lambda_1(x)\frac{x^r-1}{G_1^*(x)},\quad
\widehat l_2(x)
  =\lambda_2(x)\frac{x^s-1}{(x-1)G_2^*(x)},
\end{aligned}
\]
where $\deg\lambda(x),\deg\lambda_1(x),\deg\lambda_2(x)\leq 1$.
Therefore \[
  C_1^\perp=\left\langle
  \begin{aligned}
    &\left(
      \frac{x^r-1}{\eta_1^*(x)}
      \,\Bigm|\, 0 \,\Bigm|\, 0
    \right),\left(
      \lambda(x)\frac{x^r-1}{(x-1)\eta_1^*(x)}
      \,\Bigm|\, \frac{x^s-1}{G_2^*(x)}
      \,\Bigm|\, 0
    \right),\\
    &\left(
      \lambda_1(x)\frac{x^r-1}{(x-1)\eta_1^*(x)}
      \,\Bigm|\, \lambda_2(x)\frac{x^s-1}{(x-1)G_2^*(x)}
      \,\Bigm|\, \widehat{F}(x)
    \right)
  \end{aligned}
  \right\rangle,
  \] and  \[
  C_2^\perp=\left\langle
  \begin{aligned}
    &\left(
      \frac{x^r-1}{\eta_1^*(x)}
      \,\Bigm|\, 0 \,\mid\, 0
    \right),\left(
      \lambda(x)\frac{x^r-1}{(x-1)\eta_1^*(x)}
      \,\Bigm|\, \frac{x^s-1}{\eta_2^*(x)}
      \,\Bigm|\, 0
    \right),\\
    &\left(
      \lambda_1(x)\frac{x^r-1}{(x-1)\eta_1^*(x)}
      \,\Bigm|\, \lambda_2(x)\frac{x^s-1}{(x-1)\eta_2^*(x)}
      \,\Bigm|\,\widehat{F}(x)
    \right)
  \end{aligned}
  \right\rangle.
  \]
Since $(\eta_1(x)\mid G_2(x)\mid 0)\in C_1$ and
$\left(
  \lambda(x)\frac{x^r-1}{(x-1)\eta_1^*(x)}
  \,\Bigm|\, \frac{x^s-1}{G_2^*(x)}
  \,\Bigm|\, 0
\right)\in C_1^\perp,$
Lemma~\ref{lem:bullet-orthogonality} gives
\[
\begin{aligned}
0\equiv{}&
u^2\lambda(x)\frac{x^r-1}{(x-1)\eta_1^*(x)}
\theta_{\frac{k}{r}}(x^r)
x^{k-1-\deg\eta_1(x)}\eta_1^*(x)\\
&+u\frac{x^s-1}{G_2^*(x)}
\theta_{\frac{k}{s}}(x^s)
x^{k-1-\deg G_2(x)}G_2^*(x)
\pmod{x^k-1}.
\end{aligned}
\]
Using $\theta_{\frac{k}{r}}(x^r)(x^r-1)
=\theta_{\frac{k}{s}}(x^s)(x^s-1)
=x^k-1,$
we obtain
\begin{equation}
\frac{x^k-1}{x-1}
\bigl(u^2\lambda(x)x^{k-1-\deg\eta_1(x)}\bigr)
\equiv 0\pmod{x^k-1}.
\end{equation}
Since $x-1 \mid x^k-1$, we have $u^2\lambda(x)x^{k-1-\deg\eta_1(x)}
\equiv 0\pmod{x-1}.$
Since $x^{k-1-\deg\eta_1(x)}\equiv 1\pmod{x-1}$ and
$\deg\lambda(x)\leq 1$, it follows that $\lambda(x)=0$ or
$\lambda(x)=x-1$. Similarly, $(\eta_1(x)\mid q_2(x)\eta_2(x)\mid F(x)) \in C_2$ and $\left(
  \lambda(x)\frac{x^r-1}{(x-1)\eta_1^*(x)}
  \,\Bigm|\, \frac{x^s-1}{\eta_2^*(x)}
  \,\Bigm|\, 0
\right)\in C_2^\perp,$ we have $\lambda(x)=0$ or
$\lambda(x)=x-1$. 
Write
\[
\widehat F(x)
=\mu(x)\frac{x^t-1}{(x-1)\eta_1^*(x)F^*(x)}
\qquad\text{for some }\mu(x)\in S[x].
\]
Since $\gcd\!\left(\eta_1(x),\frac{x^t-1}{(x-1)F^*(x)}\right)=1,$
we have $\mu(x)=\eta_1^*(x)h(x)$ for some $h(x)\in S[x]$. Thus,\linebreak
$\widehat F(x)=\frac{h(x)(x^t-1)}{(x-1)F^*(x)}.$

\begin{enumerate}
  \item Since $(\eta_1(x)\mid G_2(x)\mid 0)\in C_1$ and
 $ \left(
    \lambda_1(x)\frac{x^r-1}{(x-1)\eta_1^*(x)}
    \,\Bigm|\,
    \lambda_2(x)\frac{x^s-1}{(x-1)G_2^*(x)}
    \,\Bigm|\, \widehat F(x)
  \right)\in C_1^\perp,$
  Lemma~\ref{lem:bullet-orthogonality} gives
  \[
  \begin{aligned}
  0\equiv{}&
  u^2\lambda_1(x)\frac{x^r-1}{(x-1)\eta_1^*(x)}
  \theta_{\frac{k}{r}}(x^r)
  x^{k-1-\deg\eta_1(x)}\eta_1^*(x)\\
  &+u\lambda_2(x)\frac{x^s-1}{(x-1)G_2^*(x)}
  \theta_{\frac{k}{s}}(x^s)
  x^{k-1-\deg G_2(x)}G_2^*(x)
  \pmod{x^k-1}.
  \end{aligned}
  \]
 Since $x-1 \mid x^k-1$, and $x^{k-1-\deg\eta_1(x)}\equiv 1\pmod {x-1},$ 
we obtain
  \[
  u^2\lambda_1(x)+u\lambda_2(x)\equiv 0\pmod{x-1}.
  \]
Now consider $(\eta_1(x)\mid 0\mid F(x))\in C_1$ and
 $ \left(
    \lambda_1(x)\frac{x^r-1}{(x-1)\eta_1^*(x)}
    \,\Bigm|\,
    \lambda_2(x)\frac{x^s-1}{(x-1)G_2^*(x)}
    \,\Bigm|\, \frac{h(x)(x^t-1)}{(x-1)F^*(x)}
  \right)\in C_1^\perp,$
  Lemma~\ref{lem:bullet-orthogonality} gives
  \[
  \begin{aligned}
  0\equiv{}&
  u^2\lambda_1(x)\frac{x^r-1}{(x-1)\eta_1^*(x)}
  \theta_{\frac{k}{r}}(x^r)
  x^{k-1-\deg\eta_1(x)}\eta_1^*(x)\\
  &+\frac{h(x)(x^t-1)}{(x-1)F^*(x)}
  \theta_{\frac{k}{t}}(x^t)
  x^{k-1-\deg F(x)}F^*(x)
  \pmod{x^k-1}.
  \end{aligned}
  \]
 Since $x-1 \mid x^k-1$, and $x^{k-1-\deg\eta_1(x)}\equiv 1\pmod {x-1},$ 
we obtain
  \[
  u^2\lambda_1(x)+h(x)\equiv 0\pmod{x-1}.
  \]
Moreover, the considered element is clearly orthogonal
to the remaining generator
$((x-1)\eta_1(x)\mid0\mid0)$,
since $x^r-1$ divides the product of its first coordinate
with $((x-1)\eta_1(x))^*$.
  \item Consider  $(\eta_1(x)\mid q_2(x)\eta_2(x)\mid F(x))\in C_2$ and $\left(
    \lambda_1(x)\frac{x^r-1}{(x-1)\eta_1^*(x)}
    \,\Bigm|\,
    \lambda_2(x)\frac{x^s-1}{(x-1)\eta_2^*(x)}
    \,\Bigm|\,
    \frac{h(x)(x^t-1)}{(x-1)F^*(x)}
  \right)\in C_2^\perp$.
  By Lemma~\ref{lem:bullet-orthogonality},
  \[
  \begin{aligned}
  0\equiv{}&
  u^2\lambda_1(x)\frac{x^r-1}{(x-1)\eta_1^*(x)}
  \theta_{\frac{k}{r}}(x^r)
  x^{k-1-\deg\eta_1(x)}\eta_1^*(x)\\
  &+u\lambda_2(x)q_2(x)\frac{x^s-1}{(x-1)\eta_2^*(x)}
  \theta_{\frac{k}{s}}(x^s)
  x^{k-1-\deg\eta_2(x)}\eta_2^*(x)\\
  &+\frac{h(x)(x^t-1)}{(x-1)F^*(x)}
  \theta_{\frac{k}{t}}(x^t)
  x^{k-1-\deg F(x)}F^*(x)
  \pmod{x^k-1}.
  \end{aligned}
  \]
 By simplifying, we obtain
  \begin{equation}\label{equation:second mod k}
  \begin{aligned}
  0\equiv{}&
  \frac{x^k-1}{x-1}
  \Bigl(
    u^2\lambda_1(x)x^{k-1-\deg\eta_1(x)}
    +u\lambda_2(x)q_2(x)x^{k-1-\deg\eta_2(x)}\\
  &\qquad
    +h(x)x^{k-1-\deg F(x)}
  \Bigr)
  \pmod{x^k-1}.
  \end{aligned}
  \end{equation}
 Since $x-1 \mid x^k-1$, and $x^{k-1-\deg\eta_1(x)}
  \equiv x^{k-1-\deg\eta_2(x)}
  \equiv x^{k-1-\deg F(x)}
  \equiv 1\pmod{x-1},$ gives 
 \[
  u^2\lambda_1(x)+u\lambda_2(x)q_2(x)+h(x)\equiv 0\pmod{x-1}.
  \]

Moreover, the considered element is orthogonal to
the remaining two generators
$((x-1)\eta_1(x)\mid0\mid0)$ and
$(0\mid(x-1)\eta_2(x)\mid0)$,
since
\[
\begin{aligned}
\lambda_1(x)\frac{x^r-1}{(x-1)\eta_1^*(x)}
((x-1)\eta_1(x))^*
&=\lambda_1(x)(x^r-1),\\
\lambda_2(x)\frac{x^s-1}{(x-1)\eta_2^*(x)}
((x-1)\eta_2(x))^*
&=\lambda_2(x)(x^s-1).
\end{aligned}
\]
  \item Proceeding as in part (1), the orthogonality
condition corresponding to
$(\eta_1(x)\mid G_2(x)\mid0)$ yields
$u^2\lambda_1(x)+u\lambda_2(x)
\equiv0\pmod{x-1}.$
Since the third coordinate is independent, its dual
is generated by $(x^t-1)/F^*(x)$.
Consequently, we obtain the desired representation
of $C_3^\perp$.

\item Proceeding as in part (1), the orthogonality
condition corresponding to
$(\eta_1(x)\mid0\mid F(x))$ yields
$u^2\lambda_1(x)+h(x)
\equiv0\pmod{x-1}.$
Since the second coordinate is independent, its dual
is generated by $(x^s-1)/G_2^*(x)$.
Consequently, we obtain the desired representation
of $C_4^\perp$.

\item Proceeding as in part (2), the orthogonality
condition corresponding to
$(0\mid q_2(x)\eta_2(x)\mid F(x))$ yields
$u\lambda_2(x)q_2(x)+h(x)
\equiv0\pmod{x-1}.$
Since the first coordinate is independent, its dual
is generated by $(x^r-1)/G_1^*(x)$.
Consequently, we obtain the desired representation
of $C_5^\perp$.
\end{enumerate}
\end{proof}

To determine the generator representations of the
hulls, we first investigate the projections of
$C_i$ and $C_i^\perp$ for $i\in\{1,2\}$.

Let $\pi_r:S_{r,s,t}\longrightarrow
\frac{\mathbb F_2[x]}{\langle x^r-1\rangle}$,
$\pi_s:S_{r,s,t}\longrightarrow
\frac{R[x]}{\langle x^s-1\rangle}$,
and $\pi_t:S_{r,s,t}\longrightarrow
\frac{S[x]}{\langle x^t-1\rangle}$
denote the canonical projections.

The projections of $C_i$, $i\in\{1,2\}$, follow
directly from their generator representations.
In particular, since $q_2(x)\in\{1,u,1+u\}$, we have
\[
\pi_s(C_2)
=
\langle(x-1)\eta_2(x),q_2(x)\eta_2(x)\rangle
=
\begin{cases}
\langle\eta_2(x)\rangle,
&\text{if }q_2(x)\in R^*,\\[5pt]
\langle(x-1)\eta_2(x),u\eta_2(x)\rangle,
&\text{if }q_2(x)=u.
\end{cases}
\]
For the dual code $C_1^\perp$, the orthogonality
conditions yield
\[
u^2\lambda_1(x)+u\lambda_2(x)
\equiv0\pmod{x-1},
\qquad
u^2\lambda_1(x)+h(x)
\equiv0\pmod{x-1}.
\]
Consequently, $\lambda_2(1)=u\lambda_1(1),$ $h(1)=u^2\lambda_1(1).$
As $\lambda_1(1)$ ranges over $\mathbb F_2$,
the values of $\lambda_2(1)$ and $h(1)$ range
over $\{0,u\}$ and $\{0,u^2\}$, respectively.
Thus, considering all admissible coefficient polynomials
in the dual representation, the corresponding
coefficient ideals in the second and third coordinates
are $\langle x-1,u\rangle$ and
$\langle x-1,u^2\rangle$, respectively.
Similarly, for the dual code $C_2^\perp$, the
orthogonality condition gives
\[
u^2\lambda_1(x)+u\lambda_2(x)q_2(x)+h(x)
\equiv0\pmod{x-1}.
\]
Hence, there exists $T(x)\in S[x]$ such that
$h(x)=u^2\lambda_1(x)+u\lambda_2(x)q_2(x)
+(x-1)T(x).$
As $\lambda_1(x)\in\mathbb F_2[x]$,
$\lambda_2(x)\in R[x]$, and $T(x)\in S[x]$
range over their respective polynomial rings,
the corresponding coefficient ideal in the third
coordinate is
\[
\langle x-1,u^2,uq_2(x)\rangle
=
\begin{cases}
\langle x-1,u\rangle,
&\text{if }q_2(x)\in R^*,\\[5pt]
\langle x-1,u^2\rangle,
&\text{if }q_2(x)=u.
\end{cases}
\]
Since $s$ and $t$ are odd, we have $\gcd\left(x-1,\frac{x^s-1}{x-1}\right)=1,$ $\gcd\left(x-1,\frac{x^t-1}{x-1}\right)=1.$
Hence, by the Chinese remainder theorem,
$\langle x-1,u\rangle
=\langle x-1+u\rangle$
in $R[x]/\langle x^s-1\rangle$, and
$\langle x-1,u^j\rangle
=\langle x-1+u^j\rangle,$ $ j\in\{1,2\},$
in $S[x]/\langle x^t-1\rangle$.
Combining the above observations, the canonical
projections of $C_i$ and $C_i^\perp$ are given by
\[
\begin{aligned}
\pi_r(C_i)
&=\left\langle\eta_1(x)\right\rangle,
&
\pi_r(C_i^\perp)
&=\left\langle
\frac{x^r-1}{(x-1)\eta_1^\#(x)}
\right\rangle,\\[5pt]
\pi_s(C_1)
&=\left\langle G_2(x)\right\rangle,
&
\pi_s(C_1^\perp)
&=\left\langle
(x-1+u)\frac{x^s-1}{(x-1)G_2^\#(x)}
\right\rangle,\\[5pt]
\pi_s(C_2)
&=\left\langle
(x-1)\eta_2(x),q_2(x)\eta_2(x)
\right\rangle,
&
\pi_s(C_2^\perp)
&=\left\langle
\frac{x^s-1}{(x-1)\eta_2^\#(x)}
\right\rangle,\\[5pt]
\pi_t(C_i)
&=\left\langle F(x)\right\rangle,
&
\pi_t(C_i^\perp)
&=\left\langle
h(x)\frac{x^t-1}{(x-1)F^\#(x)}
\right\rangle,
\end{aligned}
\]
where $i\in\{1,2\}$ and the polynomial $h(x)$
is chosen as
\begin{equation}\label{eq:choice-h}
h(x)=
\begin{cases}
x-1+u^2, & \text{if } i=1,\\
x-1+u, & \text{if } i=2
\text{ and } q_2(x)\in R^*,\\
x-1+u^2, & \text{if } i=2
\text{ and } q_2(x)=u.
\end{cases}
\end{equation}
Similarly, the canonical projections of $C_i$ and
$C_i^\perp$, for $i\in\{3,4,5\}$, can be obtained from
their respective generator representations by
following the same arguments.
The following theorem establishes the separability of the
hull of $C_2$ and provides its explicit generator
representation.
\begin{theorem}\label{thm:separable-hull-case1}
Let $C_2$ be a non-separable free $\mathbb{F}_2RS$-cyclic code with dual code
$C_2^\perp$. Then the hull of $C_2,$ $i.e.$ $\operatorname{Hull}(C_2)$, is a separable free
$\mathbb{F}_2RS$-cyclic code, given by

\[
\operatorname{Hull}(C_2)
=
\left\langle
\begin{array}{@{}l@{}}
\left(
  \operatorname{lcm}\!\left\{
    (x-1)\eta_1(x),\dfrac{x^r-1}{\eta_1^{\#}(x)}
  \right\}
  \,\Bigm|\,0\,\Bigm|\,0
\right),
\quad
\left(
  0\,\Bigm|\,
  \operatorname{lcm}\!\left\{
    (x-1)\eta_2(x),\dfrac{x^s-1}{\eta_2^{\#}(x)}
  \right\}
  \,\Bigm|\,0
\right),\\[4pt]
\left(
  0\,\Bigm|\,0\,\Bigm|\,
  \operatorname{lcm}\!\left\{
    (x-1)F(x),h(x)\dfrac{x^t-1}{F^{\#}(x)}
  \right\}
\right)
\end{array}
\right\rangle,
\]
where $h(x)$ is chosen as in \eqref{eq:choice-h}.
\end{theorem}

\begin{proof}
We first prove that $\operatorname{Hull}(C_2)$ is separable.
Let $(a(x)\mid b(x)\mid c(x))\in\operatorname{Hull}(C_2)$.
Since $(a(x)\mid b(x)\mid c(x))\in C_2$, evaluating the
generator representation of $C_2$ at $x=1$, we obtain
$a(1)=\mu(c(1)),$ $ b(1)=q_2(x)\tau(c(1)),$
where $\mu:S\to\mathbb F_2$ and $\tau:S\to R$ are the
natural reduction maps.
Moreover, since $(a(x)\mid b(x)\mid c(x))\in C_2^\perp$,
by Lemma~\ref{lem:bullet-orthogonality}, we have
\[
(a(x)\mid b(x)\mid c(x))\bullet
(\eta_1(x)\mid q_2(x)\eta_2(x)\mid F(x))
\equiv0\pmod{x^k-1}.
\]
Evaluating at $x=1$ and using that $r,s,t$
are odd, we obtain $u^2a(1)+uq_2(x)b(1)+c(1)=0.$
Substituting the expressions for $a(1)$ and $b(1)$,
we obtain $(1+uq_2^2(x)+u^2)c(1)=0.$
Since $1+uq_2^2(x)+u^2\in S^*$, we have $c(1)=0$,
and consequently, $a(1)=b(1)=0$. Thus,
$x-1\mid a(x),$ $x-1\mid b(x),$ $x-1\mid c(x).$
Since $r,s,t$ are pairwise coprime odd positive integers, by the Chinese remainder theorem,
there exists $e_r(x)\in\mathbb F_2[x]$ such that
$e_r(x)\equiv1\pmod{\frac{x^r-1}{x-1}}$
and $e_r(x)$ is divisible by
$(x-1)\frac{x^s-1}{x-1}\frac{x^t-1}{x-1}.$
Consequently,
\[
e_r(x)(a(x)\mid b(x)\mid c(x))
=(a(x)\mid0\mid0)\in\operatorname{Hull}(C_2).
\]
Similarly, $(0\mid b(x)\mid0)$ and
$(0\mid0\mid c(x))\in\operatorname{Hull}(C_2)$.
Hence, $\operatorname{Hull}(C_2)$ is separable.

Let $\operatorname{Hull}(C_2)$ and $C_2'$ be two
separable codes, where
\[
\operatorname{Hull}(C_2)
=\left\langle
(B_r(x)\mid0\mid0),
(0\mid B_s(x)\mid0),
(0\mid0\mid B_t(x))
\right\rangle,
\]
and
\[
C_2'
=
\left\langle
\begin{array}{@{}l@{}}
\left(
  \operatorname{lcm}\!\left\{
    (x-1)\eta_1(x),\frac{x^r-1}{\eta_1^{\#}(x)}
  \right\}
  \,\Bigm|\,0\,\Bigm|\,0
\right),
\quad
\left(
  0\,\Bigm|\,
  \operatorname{lcm}\!\left\{
    (x-1)\eta_2(x),\frac{x^s-1}{\eta_2^{\#}(x)}
  \right\}
  \,\Bigm|\,0
\right),\\[4pt]
\left(
  0\,\Bigm|\,0\,\Bigm|\,
  \operatorname{lcm}\!\left\{
    (x-1)F(x),h(x)\frac{x^t-1}{F^{\#}(x)}
  \right\}
\right)
\end{array}
\right\rangle.
\]

We first prove that
$C_2'\subseteq\operatorname{Hull}(C_2)$.
Since
$((x-1)\eta_1(x)\mid0\mid0)\in C_2$
and $\left(
\frac{x^r-1}{\eta_1^\#(x)}\mid0\mid0
\right)\in C_2^\perp,$
we have
\[
\left(
\operatorname{lcm}\left\{
(x-1)\eta_1(x),\frac{x^r-1}{\eta_1^\#(x)}
\right\}
\mid0\mid0
\right)
\in C_2\cap C_2^\perp.
\]

Similarly, since
$(0\mid(x-1)\eta_2(x)\mid0)\in C_2$
and $\left(
0\mid\frac{x^s-1}{\eta_2^\#(x)}\mid0
\right)\in C_2^\perp,$
we obtain
\[
\left(
0\mid
\operatorname{lcm}\left\{
(x-1)\eta_2(x),\frac{x^s-1}{\eta_2^\#(x)}
\right\}
\mid0
\right)
\in C_2\cap C_2^\perp.
\]
Consider the element $\left(
0\mid0\mid
\operatorname{lcm}\left\{
(x-1)F(x),
h(x)\frac{x^t-1}{F^\#(x)}
\right\}
\right)\in C_2'.$
Since
$$(0\mid0\mid(x-1)F(x))
=(x-1)(\eta_1(x)\mid q_2(x)\eta_2(x)\mid F(x))-((x-1)\eta_1(x)\mid0\mid0)- q_2(x)(0\mid(x-1)\eta_2(x)\mid0),$$
we have $(0\mid0\mid(x-1)F(x))\in C_2$.
Moreover, $(x-1)F(x)\mid
\operatorname{lcm}\left\{
(x-1)F(x),
h(x)\frac{x^t-1}{F^\#(x)}
\right\}.$
Therefore, $\left(
0\mid0\mid
\operatorname{lcm}\left\{
(x-1)F(x),
h(x)\frac{x^t-1}{F^\#(x)}
\right\}
\right)\in C_2.$
By~\ref{def:bullet-map}, we have
\begin{align*}
&\left(
0\mid0\mid
\operatorname{lcm}\left\{
(x-1)F(x),
h(x)\frac{x^t-1}{F^\#(x)}
\right\}
\right)
\bullet(\eta_1(x)\mid q_2(x)\eta_2(x)\mid F(x))\\
&\quad=
\operatorname{lcm}\left\{
(x-1)F(x),
h(x)\frac{x^t-1}{F^\#(x)}
\right\}
F^*(x)
\theta_{\frac{k}{t}}(x^t)
x^{k-1-\deg F(x)}.
\end{align*}
Since $h(x)\frac{x^t-1}{F^\#(x)}
\mid
\operatorname{lcm}\left\{
(x-1)F(x),
h(x)\frac{x^t-1}{F^\#(x)}
\right\},$
there exists $a(x)\in S[x]$ such that
\[
\operatorname{lcm}\left\{
(x-1)F(x),
h(x)\frac{x^t-1}{F^\#(x)}
\right\}
=
a(x)h(x)\frac{x^t-1}{F^\#(x)}.
\]
Using $F^*(x)=k_3F^\#(x)$, we obtain
$\operatorname{lcm}\left\{
(x-1)F(x),
h(x)\frac{x^t-1}{F^\#(x)}
\right\}F^*(x)
=
k_3a(x)h(x)(x^t-1).$
Moreover, since
$(x^t-1)\theta_{k/t}(x^t)=x^k-1$,
it follows that
\begin{align*}
&\left(
0\mid0\mid
\operatorname{lcm}\left\{
(x-1)F(x),
h(x)\frac{x^t-1}{F^\#(x)}
\right\}
\right)
\bullet(\eta_1(x)\mid\eta_2(x)\mid F(x))\\
&\quad\equiv
k_3a(x)h(x)(x^k-1)x^{k-1-\deg F(x)}\\
&\quad\equiv0\pmod{x^k-1}.
\end{align*}
Clearly, the considered element is also orthogonal to
$((x-1)\eta_1(x)\mid0\mid0)$ and
$(0\mid(x-1)\eta_2(x)\mid0)$.
Hence, $\left(
0\mid0\mid
\operatorname{lcm}\left\{
(x-1)F(x),
h(x)\frac{x^t-1}{F^\#(x)}
\right\}
\right)\in C_2^\perp.$
Therefore,
\[
\left(
0\mid0\mid
\operatorname{lcm}\left\{
(x-1)F(x),
h(x)\frac{x^t-1}{F^\#(x)}
\right\}
\right)
\in C_2\cap C_2^\perp.
\]
Thus, $C_2'\subseteq\operatorname{Hull}(C_2)$.

We now prove the reverse inclusion.
Since $\operatorname{Hull}(C_2)\subseteq C_2$,
we have
$\pi_i(\operatorname{Hull}(C_2))
\subseteq \pi_i(C_2),$ $ i\in\{r,s,t\}.$
Consequently, $\langle B_r(x)\rangle\subseteq\langle\eta_1(x)\rangle,$ $\langle B_s(x)\rangle\subseteq\langle\eta_2(x)\rangle,$ $
\langle B_t(x)\rangle\subseteq\langle F(x)\rangle.$
Hence, $\eta_1(x)\mid B_r(x),$ $\eta_2(x)\mid B_s(x),$ $
F(x)\mid B_t(x).$ 
Similarly, since
$\operatorname{Hull}(C_2)\subseteq C_2^\perp$,
its components are orthogonal to
$(\eta_1(x)\mid  q_2(x)\eta_2(x)\mid F(x))$.
Hence,
\begin{align*}
&(B_r(x)\mid0\mid0)\bullet
(\eta_1(x)\mid  q_2(x)\eta_2(x)\mid F(x))
\equiv0,\\
&(0\mid B_s(x)\mid0)\bullet
(0\mid (x-1)\eta_2(x)\mid 0)
\equiv0,\\
&(0\mid0\mid B_t(x))\bullet
(\eta_1(x)\mid  q_2(x)\eta_2(x)\mid F(x))
\equiv0
\pmod{x^k-1}.
\end{align*}
Consequently,
\[
\frac{x^r-1}{\eta_1^\#(x)}\mid B_r(x),\qquad
\frac{x^s-1}{\eta_2^\#(x)}\mid B_s(x),\qquad
\frac{x^t-1}{F^\#(x)}\mid B_t(x).
\]
Since $x-1$ does not divide $\eta_1(x)$,
$\eta_2(x)$ or $F(x)$, we obtain
\[
(x-1)\eta_1(x)\mid B_r(x),\qquad
(x-1)\eta_2(x)\mid B_s(x),\qquad
(x-1)F(x)\mid B_t(x).
\]
Combining these divisibility relations, we obtain
$\operatorname{lcm}\left\{
(x-1)\eta_1(x),\frac{x^r-1}{\eta_1^\#(x)}
\right\}
\mid B_r(x),$\linebreak $\operatorname{lcm}\left\{
(x-1)\eta_2(x),\frac{x^s-1}{\eta_2^\#(x)}
\right\}\mid B_s(x),$ and $\operatorname{lcm}\left\{
(x-1)F(x),\frac{x^t-1}{F^\#(x)}
\right\}\mid B_t(x).$ 

Now, we show $\operatorname{lcm}\left\{
(x-1)F(x),h(x)\frac{x^t-1}{F^\#(x)}
\right\}\mid B_t(x).$ By Lemma~\ref{lem:bullet-orthogonality}, we have
\begin{align*}
&\left(0\mid0\mid\frac{x^t-1}{F^\#(x)}\right)
\bullet(\eta_1(x)\mid q_2(x)\eta_2(x)\mid F(x))\\
&\quad\equiv
\frac{x^t-1}{F^\#(x)}F^*(x)
\theta_{k/t}(x^t)x^{k-1-\deg F(x)}\\
&\quad=
k_3(x^k-1)x^{k-1-\deg F(x)}
\equiv0\pmod{x^k-1},
\end{align*}
where $F^*(x)=k_3F^\#(x)$.
Moreover, the considered element is clearly orthogonal
to the remaining two generators of $C_2$. Hence,
$\left(0\mid0\mid\frac{x^t-1}{F^\#(x)}\right)
\in C_2^\perp.$
Since $\pi_t(C_2^\perp)=
\left\langle
h(x)\frac{x^t-1}{(x-1)F^\#(x)}
\right\rangle,$
there exists $b(x)\in S[x]$ such that
\[
b(x)h(x)\frac{x^t-1}{(x-1)F^\#(x)}
\equiv
\frac{x^t-1}{F^\#(x)}
\pmod{x^t-1}.
\]
Cancelling the common monic factor
$\frac{x^t-1}{(x-1)F^\#(x)}$, we obtain
$b(x)h(x)\equiv x-1
\pmod{(x-1)F^\#(x)},$
and consequently, $b(x)h(x)\equiv x-1\pmod{F^\#(x)}.$
Since $x-1$ is invertible modulo $F^\#(x)$,
the polynomial $h(x)$ is also invertible modulo
$F^\#(x)$. Thus, there exists $a(x)\in S[x]$
such that $a(x)h(x)\equiv1\pmod{F^\#(x)}.$
Also,
$(x-1)F(x)\mid h(x)B_t(x)$ and
$h(x)\frac{x^t-1}{F^\#(x)}\mid h(x)B_t(x).$
Consequently, $\operatorname{lcm}\left\{
(x-1)F(x),h(x)\frac{x^t-1}{F^\#(x)}
\right\}\mid h(x)B_t(x).$
Moreover, since
$\frac{x^t-1}{F^\#(x)}\mid B_t(x)$ and
$a(x)h(x)\equiv1\pmod{F^\#(x)}$, we obtain
$a(x)h(x)B_t(x)\equiv B_t(x)\pmod{x^t-1}.$
Hence, in $S[x]/\langle x^t-1\rangle$, we have
\[
B_t(x)\in
\left\langle
\operatorname{lcm}\left\{
(x-1)F(x),h(x)\frac{x^t-1}{F^\#(x)}
\right\}
\right\rangle.
\]
Combining this with the preceding divisibility
relations for $B_r(x)$ and $B_s(x)$, we obtain
$\operatorname{Hull}(C_2)\subseteq C_2'$.
Combining both inclusions, we obtain
\[
\operatorname{Hull}(C_2)
=
\left\langle
\begin{array}{@{}l@{}}
\left(
\operatorname{lcm}\!\left\{
(x-1)\eta_1(x),\frac{x^r-1}{\eta_1^\#(x)}
\right\}
\,\Bigm|\,0\,\Bigm|\,0
\right),
\quad
\left(
0\,\Bigm|\,
\operatorname{lcm}\!\left\{
(x-1)\eta_2(x),\frac{x^s-1}{\eta_2^\#(x)}
\right\}
\,\Bigm|\,0
\right),\\[4pt]
\left(
0\,\Bigm|\,0\,\Bigm|\,
\operatorname{lcm}\!\left\{
(x-1)F(x),h(x)\frac{x^t-1}{F^\#(x)}
\right\}
\right)
\end{array}
\right\rangle.
\]

\end{proof}

\begin{example}
Let $C_2=\left\langle
(x-1\mid0\mid0),
(0\mid x-1\mid0),
(1\mid1\mid x^3+x+1)
\right\rangle$
be a non-separable free $\mathbb{F}_2RS$-cyclic code
in $S_{3,5,7}$. The dual of $C_2$ is given by
\begin{align*}
C_2^\perp=\Big\langle&
(x^2+x+1\mid0\mid u^2(x^3+x+1)),(0\mid x^4+x^3+x^2+x+1\mid u(x^3+x+1)),\\
&(0\mid0\mid x^4+x^3+x^2+1)
\Big\rangle.
\end{align*}
By Theorem~\ref{thm:separable-hull-case1},
$\operatorname{Hull}(C_2)$ is a separable free
$\mathbb{F}_2RS$-cyclic code.
Since $q_2(x)=1$, by \eqref{eq:choice-h}, we have
$h(x)=x-1+u$. Consequently,
\[
\operatorname{Hull}(C_2)
=\left\langle
(x^3-1\mid0\mid0),
(0\mid x^5-1\mid0),
(0\mid0\mid h(x)(x^4+x^3+x^2+1))
\right\rangle.
\]
Since $h(x)$ is invertible modulo $F^\#(x)$,
we obtain the equivalent generator representation
\[
\operatorname{Hull}(C_2)
=\left\langle
(x^3-1\mid0\mid0),
(0\mid x^5-1\mid0),
(0\mid0\mid x^4+x^3+x^2+1)
\right\rangle.
\]
\end{example}
As an immediate consequence of the preceding hull
characterization, we obtain a sufficient condition
for $C_2$ to be an LCD code.
\begin{corollary}\label{cor:lcd-case1}
Under the assumptions of
Theorem~\ref{thm:separable-hull-case1}, if $B_r(x)=x^r-1,$
$B_s(x)=x^s-1,$ and
$B_t(x)=x^t-1,$
then $C_2$ is an LCD code.
\end{corollary}

\begin{proof}
By Theorem~\ref{thm:separable-hull-case1},
\[
\operatorname{Hull}(C_2)
=
\left\langle
(x^r-1\mid0\mid0),\,
(0\mid x^s-1\mid0),\,
(0\mid0\mid x^t-1)
\right\rangle
=\{0\}.
\]
Hence $C_2\cap C_2^\perp=\{0\},$
and therefore $C_2$ is LCD.
\end{proof}

We now extend the preceding result to the remaining four
families of non-separable free $\mathbb{F}_2RS$-cyclic codes
and establish the generator representations of their hulls.
\begin{theorem}\label{thm:remaining-hulls}
Let $C_1,C_3,C_4$, and $C_5$ be the non-separable free
$\mathbb{F}_2RS$-cyclic codes described in
Theorem~\ref{thm:generator}. Then their hulls are separable
free $\mathbb{F}_2RS$-cyclic codes and have the
following generator representations:
\begin{enumerate}

\item $\resizebox{\linewidth}{!}{$\displaystyle
\operatorname{Hull}(C_1)=
\left\langle
\left(\operatorname{lcm}\left\{
(x-1)\eta_1(x),\frac{x^r-1}{\eta_1^\#(x)}
\right\}\mid0\mid0\right),
\left(0\mid\operatorname{lcm}\left\{
(x-1)G_2(x),\frac{x^s-1}{G_2^\#(x)}
\right\}\mid0\right),
\left(0\mid0\mid\operatorname{lcm}\left\{
(x-1)F(x),h(x)\frac{x^t-1}{F^\#(x)}
\right\}\right)
\right\rangle.
$}$

\item $\resizebox{\linewidth}{!}{$\displaystyle
\operatorname{Hull}(C_3)=
\left\langle
\left(\operatorname{lcm}\left\{
(x-1)\eta_1(x),\frac{x^r-1}{\eta_1^\#(x)}
\right\}\mid0\mid0\right),
\left(0\mid\operatorname{lcm}\left\{
(x-1)G_2(x),\frac{x^s-1}{G_2^\#(x)}
\right\}\mid0\right),
\left(0\mid0\mid\operatorname{lcm}\left\{
F(x),h(x)\frac{x^t-1}{F^\#(x)}
\right\}\right)
\right\rangle.
$}$

\item $\resizebox{\linewidth}{!}{$\displaystyle
\operatorname{Hull}(C_4)=
\left\langle
\left(\operatorname{lcm}\left\{
(x-1)\eta_1(x),\frac{x^r-1}{\eta_1^\#(x)}
\right\}\mid0\mid0\right),
\left(0\mid\operatorname{lcm}\left\{
G_2(x),\frac{x^s-1}{G_2^\#(x)}
\right\}\mid0\right),
\left(0\mid0\mid\operatorname{lcm}\left\{
(x-1)F(x),h(x)\frac{x^t-1}{F^\#(x)}
\right\}\right)
\right\rangle.
$}$

\item $\resizebox{\linewidth}{!}{$\displaystyle
\operatorname{Hull}(C_5)=
\left\langle
\left(\operatorname{lcm}\left\{
G_1(x),\frac{x^r-1}{G_1^\#(x)}
\right\}\mid0\mid0\right),
\left(0\mid\operatorname{lcm}\left\{
(x-1)\eta_2(x),\frac{x^s-1}{\eta_2^\#(x)}
\right\}\mid0\right),
\left(0\mid0\mid\operatorname{lcm}\left\{
(x-1)F(x),h(x)\frac{x^t-1}{F^\#(x)}
\right\}\right)
\right\rangle.
$}$
\end{enumerate}where
\[
h(x)=
\begin{cases}
x-1+u^2, & \text{for }C_1\text{ and }C_4,\\
1, & \text{for }C_3,\\
x-1+u, & \text{for }C_5\text{ with }q_2(x)\in R^*,\\
x-1+u^2, & \text{for }C_5\text{ with }q_2(x)=u.
\end{cases}
\]
\end{theorem}

\begin{proof}
The proof proceeds along the same lines as that of
Theorem~\ref{thm:separable-hull-case1}, using the respective
generator representations of $C_1,C_3,C_4$, and $C_5$.
\end{proof}
\begin{example}
Let $C_5=\left\langle
(1\mid0\mid0),
(0\mid x-1\mid0),
(0\mid u\mid x^3+x+1)
\right\rangle$
be a non-separable free $\mathbb{F}_2RS$-cyclic
code in $S_{3,5,7}$.
Here, $G_1(x)=1$, $\eta_2(x)=1$,
$q_2(x)=u$, and $F(x)=x^3+x+1$.

Since $q_2(x)=u$, we have $h(x)=x-1+u^2$.
By Theorem~\ref{thm:remaining-hulls}, the hull of
$C_5$ is given by
\[
\operatorname{Hull}(C_5)
=\left\langle
\begin{aligned}
(x^3-1\mid0\mid0),(0\mid x^5-1\mid0),(0\mid0\mid h(x)(x^4+x^3+x^2+1))
\end{aligned}
\right\rangle.
\]
Since $h(x)$ is invertible modulo $F^\#(x)$,
we obtain the equivalent generator representation
\[
\operatorname{Hull}(C_5)
=\left\langle
(x^3-1\mid0\mid0),
(0\mid x^5-1\mid0),
(0\mid0\mid x^4+x^3+x^2+1)
\right\rangle.
\]
\end{example}

\section{2-dimensions and enumeration of separable hulls of
\texorpdfstring{$\mathbb{F}_2RS$}{F2RS}-cyclic codes}

\subsection{Factorizations of
\texorpdfstring{$x^r-1$, $x^s-1$, and $x^t-1$}
{x\string^r-1, x\string^s-1, and x\string^t-1}}
We now present the complete factorizations of
$x^r-1$, $x^s-1$, and $x^t-1$ over $\mathbb{F}_2$,
where $r$, $s$, and $t$ are pairwise coprime odd
positive integers. For further details on these
factorizations, we refer to
\cite{sangwisut2015}. Define
\[
\mathcal{N}_2=
\left\{n\in\mathbb{N}:n\mid 2^j+1
\text{ for some positive integer }j\right\}.
\]
For $n\in\{r,s,t\}$, let $\operatorname{ord}_n(2)$
denote the multiplicative order of $2$ modulo $n$.
Since $n$ is an odd prime, we have
\[
x^n-1=(x-1)Q_n(x),
\qquad
Q_n(x)=\prod_{i=1}^{n-1}(x-\xi^i),
\]
where $\xi$ is a primitive $n$th root of unity
in a suitable field extension of $\mathbb{F}_2$.

 The polynomial $Q_n(x)$ factors into
$\frac{n-1}{\operatorname{ord}_n(2)}$ distinct
monic irreducible polynomials over $\mathbb{F}_2$,
each of degree $\operatorname{ord}_n(2)$.
Moreover, if $n\in\mathcal{N}_2$, all these
irreducible factors are self-reciprocal;
otherwise, they occur in distinct reciprocal pairs.

Hence, the irreducible factorizations of $x^r-1$, $x^s-1$,
and $x^t-1$ over $\mathbb{F}_2$ are given by
\begin{align}
x^r-1
&=
\left(
\prod_{\substack{i\mid r\\ i\in\mathcal{N}_2}}
\prod_{k=1}^{\gamma(i,2)} g_{ki}(x)
\right)
\left(
\prod_{\substack{i\mid r\\ i\notin\mathcal{N}_2}}
\prod_{k=1}^{\beta(i,2)} f_{ki}(x)f_{ki}^{\#}(x)
\right),
\label{eq:binary-factorization}\\
x^s-1
&=
\left(
\prod_{\substack{j\mid s\\ j\in\mathcal{N}_2}}
\prod_{k=1}^{\gamma(j,2)} h_{kj}(x)
\right)
\left(
\prod_{\substack{j\mid s\\ j\notin\mathcal{N}_2}}
\prod_{k=1}^{\beta(j,2)} p_{kj}(x)p_{kj}^{\#}(x)
\right),
\label{eq:R-factorization}\\
x^t-1
&=
\left(
\prod_{\substack{\ell\mid t\\ \ell\in\mathcal{N}_2}}
\prod_{k=1}^{\gamma(\ell,2)} q_{k\ell}(x)
\right)
\left(
\prod_{\substack{\ell\mid t\\ \ell\notin\mathcal{N}_2}}
\prod_{k=1}^{\beta(\ell,2)} a_{k\ell}(x)a_{k\ell}^{\#}(x)
\right),
\label{eq:S-factorization}
\end{align}
where the exponent parameters for each factorization are given by
\begin{align*}
\gamma(i,2)
&=\frac{\phi(i)}{\operatorname{ord}_i(2)},
\qquad
\beta(i,2)
=\frac{\phi(i)}{2\operatorname{ord}_i(2)},\\[4pt]
\gamma(j,2)
&=\frac{\phi(j)}{\operatorname{ord}_j(2)},
\qquad
\beta(j,2)
=\frac{\phi(j)}{2\operatorname{ord}_j(2)},\\[4pt]
\gamma(\ell,2)
&=\frac{\phi(\ell)}{\operatorname{ord}_{\ell}(2)},
\qquad
\beta(\ell,2)
=\frac{\phi(\ell)}{2\operatorname{ord}_{\ell}(2)}.
\end{align*}
Here $\phi$ denotes Euler's totient function. The corresponding factorization
indices are given by
$m_1
=\sum_{\substack{i\mid r\\ i\in\mathcal{N}_2}}\gamma(i,2),$
$m_2
=\sum_{\substack{i\mid r\\ i\notin\mathcal{N}_2}}\beta(i,2),$
$p_1=\sum_{\substack{j\mid s\\ j\in\mathcal{N}_2}}\gamma(j,2),$
$p_2
=\sum_{\substack{j\mid s\\ j\notin\mathcal{N}_2}}\beta(j,2),$
$q_1
=\sum_{\substack{\ell\mid t\\ \ell\in\mathcal{N}_2}}\gamma(\ell,2),$ and
$q_2=\sum_{\substack{\ell\mid t\\ \ell\notin\mathcal{N}_2}}\beta(\ell,2).$
Thus, $m_1$, $p_1$, and $q_1$ count the self-reciprocal factors,
including $x-1$, while $m_2$, $p_2$, and $q_2$ count the
reciprocal pairs in the respective factorizations.

We now define the natural residue homomorphisms
\[
\mu_R:R[x]\longrightarrow\mathbb{F}_2[x]
\quad\text{and}\quad
\mu_S:S[x]\longrightarrow\mathbb{F}_2[x].
\]

\begin{definition}
A polynomial  and $f(x)\in R[x]$ (respectively, $S[x]$)
is said to be basic irreducible if $\mu_R(f(x))$
(respectively, $\mu_S(f(x))$) is irreducible
over $\mathbb{F}_2$.
\end{definition}

Since $r$, $s$, and $t$ are odd, the polynomials
$x^r-1$, $x^s-1$, and $x^t-1$ are square-free
over $\mathbb{F}_2$. Consequently, their irreducible
factors are pairwise coprime within each
factorization. As $\mathbb{F}_2$ is naturally
embedded in both
$R=\mathbb{F}_2[u]/\langle u^2\rangle$ and
$S=\mathbb{F}_2[u]/\langle u^3\rangle$,
the factorizations given in
\eqref{eq:R-factorization} and
\eqref{eq:S-factorization} also hold over
$R$ and $S$, respectively. Furthermore, the
corresponding irreducible factors over
$\mathbb{F}_2$ are monic basic irreducible
polynomials over $R$ and $S$, respectively,
and remain pairwise coprime, since the
corresponding B\'ezout identities over
$\mathbb{F}_2[x]$ also hold over $R[x]$ and $S[x]$.

\subsection{2-dimensions}
Vazirani, Saran, and Rajan~\cite{vazirani1996efficient} used
$p$-generator sequences and $p$-linear combinations to study
codes over finite Abelian $p$-groups. Their approach relates
the $p$-dimension of a code $\mathcal{C}$ to its cardinality
through the identity $\dim_p(\mathcal{C})=\log_p|\mathcal{C}|$.
Motivated by this approach, we use the $2$-dimension to measure
the size of the hull of an $\mathbb{F}_2RS$-cyclic code.
Since $\mathbb{F}_2$ is naturally embedded
in both $R$ and $S$, so every such code $\mathcal{C}$ is an $\mathbb{F}_2$-vector space.
Consequently, its $2$-dimension coincides with its binary
vector-space dimension and is given by
$\dim_2(\mathcal{C})=\log_2|\mathcal{C}|.$

Now onward, we focus on determining the
$2$-dimension of the separable hull of the non-separable
$\mathbb{F}_2RS$-cyclic code $C_2$.
The corresponding results for $C_1$, $C_3$, $C_4$,
and $C_5$ can be obtained in a similar manner
using the generator representations given in
Theorem~\ref{thm:remaining-hulls}.


\begin{theorem}\label{thm:hull separable dimension}
Let $C_2$ be a non-separable free $\mathbb{F}_2RS$-cyclic
code described in Theorem~\ref{thm:generator}.
Then the $2$-dimension of its hull is given by
\begin{equation}
\begin{aligned}
\dim_2(\operatorname{Hull}(C_2))
={}&\sum_{\substack{i\mid r\\i\notin\mathcal{N}_2}}
\operatorname{ord}_i(2)b_i
+2\sum_{\substack{j\mid s\\j\notin\mathcal{N}_2}}
\operatorname{ord}_j(2)d_j+3\sum_{\substack{k\mid t\\k\notin\mathcal{N}_2}}
\operatorname{ord}_k(2)e_k,
\end{aligned}
\end{equation}
where
$0\leq b_i\leq\beta(i,2)$,
$0\leq d_j\leq\beta(j,2)$, and
$0\leq e_k\leq\beta(k,2)$.
\end{theorem}
\begin{proof}
\begingroup
\setlength{\jot}{2pt}
\setlength{\abovedisplayskip}{5pt}
\setlength{\belowdisplayskip}{5pt}
\setlength{\abovedisplayshortskip}{3pt}
\setlength{\belowdisplayshortskip}{3pt}

Let $C_2$ be a non-separable free $\mathbb{F}_2RS$-
cyclic code. Then
\begin{align*}
\eta_1(x)
={}&
\prod_{\substack{i\mid r\\i\in \mathcal{N}_2,\ i\neq1}}
\left(
\prod_{k=1}^{\gamma(i,2)}
(g_{ki}(x))^{a_{ki}}
\right)
\prod_{\substack{i\mid r\\i\notin \mathcal{N}_2}}
\left(
\prod_{k=1}^{\beta(i,2)}
(f_{ki}(x))^{v_{ki}}
(f_{ki}^{\#}(x))^{w_{ki}}
\right),\\
\eta_2(x)
={}&
\prod_{\substack{j\mid s\\j\in \mathcal{N}_2,\ j\neq1}}
\left(
\prod_{k=1}^{\gamma(j,2)}
(h_{kj}(x))^{x_{kj}}
\right)
\prod_{\substack{j\mid s\\j\notin \mathcal{N}_2}}
\left(
\prod_{k=1}^{\beta(j,2)}
(p_{kj}(x))^{y_{kj}}
(p_{kj}^{\#}(x))^{z_{kj}}
\right),
\end{align*}
and
\begin{align*}
F(x)
={}&
\prod_{\substack{\ell\mid t\\
\ell\in \mathcal{N}_2,\ \ell\neq1}}
\left(
\prod_{k=1}^{\gamma(\ell,2)}
(q_{k\ell}(x))^{m_{k\ell}}
\right)
\prod_{\substack{\ell\mid t\\\ell\notin \mathcal{N}_2}}
\left(
\prod_{k=1}^{\beta(\ell,2)}
(a_{k\ell}(x))^{\alpha_{k\ell}}
(a_{k\ell}^{\#}(x))^{\delta_{k\ell}}
\right),
\end{align*}
where
$\gamma(n,2)=\frac{\phi(n)}{\operatorname{ord}_n(2)}$
for $n\in\mathcal{N}_2$, $n\neq1$,
$\beta(n,2)=\frac{\phi(n)}{2\operatorname{ord}_n(2)}$
for $n\notin\mathcal{N}_2$, and
$a_{ki},$ $v_{ki},$ $ w_{ki},$ $x_{kj},$ $y_{kj},$ $z_{kj},$
$m_{k\ell},$ $\alpha_{k\ell},$ $\delta_{k\ell}
\in\{0,1\}.$

Therefore,
\begin{align*}
O_1(x)
&=\operatorname{lcm}\left\{
(x-1)\eta_1(x),
\frac{x^r-1}{\eta_1^\#(x)}
\right\}\\
&=(x-1)
\prod_{\substack{i\mid r\\i\in \mathcal{N}_2,\ i\neq1}}
\left(
\prod_{k=1}^{\gamma(i,2)}
(g_{ki}(x))^{\max\{a_{ki},1-a_{ki}\}}
\right)\\
&\quad\times
\prod_{\substack{i\mid r\\i\notin \mathcal{N}_2}}
\left(
\prod_{k=1}^{\beta(i,2)}
(f_{ki}(x))^{\max\{v_{ki},1-w_{ki}\}}
(f_{ki}^{\#}(x))^{\max\{w_{ki},1-v_{ki}\}}
\right).
\end{align*}

Similarly,
\begin{align*}
O_2(x)
&=\operatorname{lcm}\left\{
(x-1)\eta_2(x),
\frac{x^s-1}{\eta_2^\#(x)}
\right\}\\
&=(x-1)
\prod_{\substack{j\mid s\\j\in \mathcal{N}_2,\ j\neq1}}
\left(
\prod_{k=1}^{\gamma(j,2)}
(h_{kj}(x))^{\max\{x_{kj},1-x_{kj}\}}
\right)\\
&\quad\times
\prod_{\substack{j\mid s\\j\notin \mathcal{N}_2}}
\left(
\prod_{k=1}^{\beta(j,2)}
(p_{kj}(x))^{\max\{y_{kj},1-z_{kj}\}}
(p_{kj}^{\#}(x))^{\max\{z_{kj},1-y_{kj}\}}
\right).
\end{align*}

Also, since $h(x)$ is invertible modulo $F^\#(x)$,
by Theorem~\ref{thm:separable-hull-case1}, we have
\begin{align*}
O_3(x)
&=\operatorname{lcm}\left\{
(x-1)F(x),
\frac{h(x)(x^t-1)}{F^\#(x)}
\right\}\\
&=h(x)\operatorname{lcm}\left\{
(x-1)F(x),\frac{x^t-1}{F^\#(x)}
\right\}\\
&=(x-1)h(x)\operatorname{lcm}\left\{
F(x),\frac{x^t-1}{(x-1)F^\#(x)}
\right\}\\
&=(x-1)h(x)
\prod_{\substack{\ell\mid t\\
\ell\in \mathcal{N}_2,\ \ell\neq1}}
\left(
\prod_{k=1}^{\gamma(\ell,2)}
(q_{k\ell}(x))^{\max\{m_{k\ell},1-m_{k\ell}\}}
\right)\\
&\quad\times
\prod_{\substack{\ell\mid t\\\ell\notin \mathcal{N}_2}}
\left(
\prod_{k=1}^{\beta(\ell,2)}
(a_{k\ell}(x))^{\max\{\alpha_{k\ell},1-\delta_{k\ell}\}}
(a_{k\ell}^{\#}(x))^{\max\{\delta_{k\ell},1-\alpha_{k\ell}\}}
\right),
\end{align*}
where
\begin{align*}
\max\{a_{ki},1-a_{ki}\}&=1,\qquad
\max\{x_{kj},1-x_{kj}\}=1,\qquad
\max\{m_{k\ell},1-m_{k\ell}\}=1,
\end{align*}
and
\begin{align*}
1&\leq
\max\{v_{ki},1-w_{ki}\}
+\max\{w_{ki},1-v_{ki}\}\leq2,\\
1&\leq
\max\{y_{kj},1-z_{kj}\}
+\max\{z_{kj},1-y_{kj}\}\leq2,\\
1&\leq
\max\{\alpha_{k\ell},1-\delta_{k\ell}\}
+\max\{\delta_{k\ell},1-\alpha_{k\ell}\}\leq2.
\end{align*}
Since  $x-1$ and $h(x)$ are units
modulo $\frac{x^t-1}{x-1}$, it follows that
$|\langle O_3(x)\rangle|
=8^{(t-1)-(\deg(O_5)-2)}
=8^{t+1-\deg(O_5)}.$ Thus,
\begingroup
\allowdisplaybreaks[4]
\begin{align*}
&\dim_2(\operatorname{Hull}(C_2))\\
&=r-\deg(O_1)
+2(s-\deg(O_3))
+3(t+1-\deg(O_5))\\
&=
\Bigg[
\sum_{\substack{i\mid r\\i\in \mathcal{N}_2,\ i\neq1}}
\operatorname{ord}_i(2)
\sum_{k=1}^{\gamma(i,2)}1+
\sum_{\substack{i\mid r\\i\notin \mathcal{N}_2}}
\operatorname{ord}_i(2)
\sum_{k=1}^{\beta(i,2)}2\\
&\qquad-
\sum_{\substack{i\mid r\\i\in \mathcal{N}_2,\ i\neq1}}
\operatorname{ord}_i(2)
\sum_{k=1}^{\gamma(i,2)}
\max\{a_{ki},1-a_{ki}\}\\
&\qquad-
\sum_{\substack{i\mid r\\i\notin \mathcal{N}_2}}
\operatorname{ord}_i(2)
\sum_{k=1}^{\beta(i,2)}
\Big(
\max\{v_{ki},1-w_{ki}\}
+\max\{w_{ki},1-v_{ki}\}
\Big)
\Bigg]\\
&\quad+
2\Bigg[
\sum_{\substack{j\mid s\\j\in \mathcal{N}_2,\ j\neq1}}
\operatorname{ord}_j(2)
\sum_{k=1}^{\gamma(j,2)}1+
\sum_{\substack{j\mid s\\j\notin \mathcal{N}_2}}
\operatorname{ord}_j(2)
\sum_{k=1}^{\beta(j,2)}2\\
&\qquad-
\sum_{\substack{j\mid s\\j\in \mathcal{N}_2,\ j\neq1}}
\operatorname{ord}_j(2)
\sum_{k=1}^{\gamma(j,2)}
\max\{x_{kj},1-x_{kj}\}\\
&\qquad-
\sum_{\substack{j\mid s\\j\notin \mathcal{N}_2}}
\operatorname{ord}_j(2)
\sum_{k=1}^{\beta(j,2)}
\Big(
\max\{y_{kj},1-z_{kj}\}
+\max\{z_{kj},1-y_{kj}\}
\Big)
\Bigg]\\
&\quad+
3\Bigg[
\sum_{\substack{\ell\mid t\\
\ell\in \mathcal{N}_2,\ \ell\neq1}}
\operatorname{ord}_\ell(2)
\sum_{k=1}^{\gamma(\ell,2)}1+
\sum_{\substack{\ell\mid t\\\ell\notin \mathcal{N}_2}}
\operatorname{ord}_\ell(2)
\sum_{k=1}^{\beta(\ell,2)}2\\
&\qquad-
\sum_{\substack{\ell\mid t\\
\ell\in \mathcal{N}_2,\ \ell\neq1}}
\operatorname{ord}_\ell(2)
\sum_{k=1}^{\gamma(\ell,2)}
\max\{m_{k\ell},1-m_{k\ell}\}\\
&\qquad-
\sum_{\substack{\ell\mid t\\\ell\notin \mathcal{N}_2}}
\operatorname{ord}_\ell(2)
\sum_{k=1}^{\beta(\ell,2)}
\Big(
\max\{\alpha_{k\ell},1-\delta_{k\ell}\}
+\max\{\delta_{k\ell},1-\alpha_{k\ell}\}
\Big)
\Bigg].
\end{align*}
\endgroup
Since all the self-reciprocal contributions cancel,
we obtain
\begin{align*}
\dim_2(\operatorname{Hull}(C_2))
={}&
\sum_{\substack{i\mid r\\i\notin\mathcal{N}_2}}
\operatorname{ord}_i(2)
\sum_{k=1}^{\beta(i,2)}2\\
&-
\sum_{\substack{i\mid r\\i\notin\mathcal{N}_2}}
\operatorname{ord}_i(2)
\sum_{k=1}^{\beta(i,2)}
\Big(
\max\{v_{ki},1-w_{ki}\}
+\max\{w_{ki},1-v_{ki}\}
\Big)\\
&+
2\Bigg[
\sum_{\substack{j\mid s\\j\notin\mathcal{N}_2}}
\operatorname{ord}_j(2)
\sum_{k=1}^{\beta(j,2)}2\\
&\qquad-
\sum_{\substack{j\mid s\\j\notin\mathcal{N}_2}}
\operatorname{ord}_j(2)
\sum_{k=1}^{\beta(j,2)}
\Big(
\max\{y_{kj},1-z_{kj}\}
+\max\{z_{kj},1-y_{kj}\}
\Big)
\Bigg]\\
&+
3\Bigg[
\sum_{\substack{\ell\mid t\\\ell\notin\mathcal{N}_2}}
\operatorname{ord}_\ell(2)
\sum_{k=1}^{\beta(\ell,2)}2\\
&\qquad-
\sum_{\substack{\ell\mid t\\\ell\notin\mathcal{N}_2}}
\operatorname{ord}_\ell(2)
\sum_{k=1}^{\beta(\ell,2)}
\Big(
\max\{\alpha_{k\ell},1-\delta_{k\ell}\}
+\max\{\delta_{k\ell},1-\alpha_{k\ell}\}
\Big)
\Bigg]\\
={}&
\sum_{\substack{i\mid r\\i\notin\mathcal{N}_2}}
\operatorname{ord}_i(2)
\sum_{k=1}^{\beta(i,2)}b_{ki}+
2\sum_{\substack{j\mid s\\j\notin\mathcal{N}_2}}
\operatorname{ord}_j(2)
\sum_{k=1}^{\beta(j,2)}d_{kj}+
3\sum_{\substack{\ell\mid t\\\ell\notin\mathcal{N}_2}}
\operatorname{ord}_\ell(2)
\sum_{k=1}^{\beta(\ell,2)}e_{k\ell},
\end{align*}
where
\begin{align*}
b_{ki}
&=2-\Big(
\max\{v_{ki},1-w_{ki}\}
+\max\{w_{ki},1-v_{ki}\}
\Big),\\
d_{kj}
&=2-\Big(
\max\{y_{kj},1-z_{kj}\}
+\max\{z_{kj},1-y_{kj}\}
\Big),\\
e_{k\ell}
&=2-\Big(
\max\{\alpha_{k\ell},1-\delta_{k\ell}\}
+\max\{\delta_{k\ell},1-\alpha_{k\ell}\}
\Big).
\end{align*}

Therefore,
\begin{align*}
\dim_2(\operatorname{Hull}(C_2))
={}&
\sum_{\substack{i\mid r\\i\notin \mathcal{N}_2}}
\operatorname{ord}_i(2)
\sum_{k=1}^{\beta(i,2)}b_{ki}+
2\sum_{\substack{j\mid s\\j\notin \mathcal{N}_2}}
\operatorname{ord}_j(2)
\sum_{k=1}^{\beta(j,2)}d_{kj}+
3\sum_{\substack{\ell\mid t\\\ell\notin \mathcal{N}_2}}
\operatorname{ord}_\ell(2)
\sum_{k=1}^{\beta(\ell,2)}e_{k\ell}\\
={}&
\sum_{\substack{i\mid r\\i\notin \mathcal{N}_2}}
\operatorname{ord}_i(2)\cdot b_i+
2\sum_{\substack{j\mid s\\j\notin \mathcal{N}_2}}
\operatorname{ord}_j(2)\cdot d_j+
3\sum_{\substack{\ell\mid t\\\ell\notin \mathcal{N}_2}}
\operatorname{ord}_\ell(2)\cdot e_\ell,
\end{align*}
where
$b_i=\sum_{k=1}^{\beta(i,2)}b_{ki}$,
$d_j=\sum_{k=1}^{\beta(j,2)}d_{kj}$, and
$e_\ell=\sum_{k=1}^{\beta(\ell,2)}e_{k\ell}$.
Since $b_{ki},d_{kj},e_{k\ell}\in\{0,1\}$,
we have $0\leq b_i\leq\beta(i,2)$,
$0\leq d_j\leq\beta(j,2)$, and
$0\leq e_\ell\leq\beta(\ell,2)$.

\endgroup
\end{proof}

\begin{remark}
Using the generator representations given in
Theorem~\ref{thm:remaining-hulls} and proceeding
along the same lines as in
Theorem~\ref{thm:hull separable dimension},
we observe that the same $2$-dimension formula
also holds for the hulls of $C_1$, $C_3$, $C_4$,
and $C_5$, since the self-reciprocal irreducible
factors, including $x-1$, do not contribute to
the $2$-dimension of the hull.
\end{remark}

Based on the preceding results, we present an algorithm
to compute all possible $2$-dimensions of the hulls of
non-separable free $\mathbb{F}_2RS$-cyclic codes.

\begin{algorithm}[H]
\caption{To determine all possible $2$-dimensions
of hulls of non-separable free $\mathbb{F}_2RS$-cyclic codes.}
\label{alg:hull-dimension}

\textbf{Input:} Pairwise coprime odd positive
integers $r$, $s$, and $t$.

\textbf{Output:} All possible $2$-dimensions of hulls
of non-separable $\mathbb{F}_2RS$-cyclic codes
in the prescribed family.

\begin{enumerate}
\renewcommand{\labelenumi}{\roman{enumi}.}

\item List all positive divisors $i$ of $r$ and
consider the following cases:
\begin{itemize}
\item If $i\in\mathcal{N}_2$, $i\neq 1$, then
determine the numbers $\operatorname{ord}_i(2)$
and $\gamma(i,2)=\frac{\phi(i)}{\operatorname{ord}_i(2)}$.

\item If $i\notin\mathcal{N}_2$, then determine
the numbers $\operatorname{ord}_i(2)$ and
$\beta(i,2)=\frac{\phi(i)}{2\operatorname{ord}_i(2)}$.
\end{itemize}

\item List all positive divisors $j$ of $s$ and
consider the following cases:
\begin{itemize}
\item If $j\in\mathcal{N}_2$, $j\neq 1$, then
determine the numbers $\operatorname{ord}_j(2)$
and $\gamma(j,2)=\frac{\phi(j)}{\operatorname{ord}_j(2)}$.

\item If $j\notin\mathcal{N}_2$, then determine
the numbers $\operatorname{ord}_j(2)$ and
$\beta(j,2)=\frac{\phi(j)}{2\operatorname{ord}_j(2)}$.
\end{itemize}

\item List all positive divisors $m$ of $t$ and
consider the following cases:
\begin{itemize}
\item If $m\in\mathcal{N}_2$, $m\neq 1$, then
determine the numbers $\operatorname{ord}_m(2)$
and $\gamma(m,2)=\frac{\phi(m)}{\operatorname{ord}_m(2)}$.

\item If $m\notin\mathcal{N}_2$, then determine
the numbers $\operatorname{ord}_m(2)$ and
$\beta(m,2)=\frac{\phi(m)}{2\operatorname{ord}_m(2)}$.
\end{itemize}

\item Compute 
$\dim_2(\operatorname{Hull}(C_2))
=
\sum_{\substack{i\mid r\\i\notin\mathcal{N}_2}}
\operatorname{ord}_i(2)b_i
+2\sum_{\substack{j\mid s\\j\notin\mathcal{N}_2}}
\operatorname{ord}_j(2)d_j
+3\sum_{\substack{m\mid t\\m\notin\mathcal{N}_2}}
\operatorname{ord}_m(2)e_m,$
where $0\leq b_i\leq\beta(i,2),$
$0\leq d_j\leq\beta(j,2),$
$0\leq e_m\leq\beta(m,2),$
and $b_i,d_j,e_m$ are integers.

\end{enumerate}
\end{algorithm}

\begin{remark}
Let $\mathcal{M}$ be the multi-set defined as
\begin{align*}
\mathcal{M}
={}&
\left\{
\beta(i,2)\odot\operatorname{ord}_i(2);
\ i\mid r,\ i\notin\mathcal{N}_2
\right\}\cup
\left\{
\beta(j,2)\odot(2\operatorname{ord}_j(2));
\ j\mid s,\ j\notin\mathcal{N}_2
\right\}\\
&\quad\cup
\left\{
\beta(m,2)\odot(3\operatorname{ord}_m(2));
\ m\mid t,\ m\notin\mathcal{N}_2
\right\},
\end{align*}
where $\cup$ denotes multi-set union and the notation
$a\odot b$ represents the element $b$ occurring
with multiplicity $a$, that is, $a \odot b=
\underbrace{b,b,\ldots,b}_{a\text{-copies}}.$
Each possible $2$-dimension of a separable hull
corresponds to the sum of the elements of a
sub multi-set of $\mathcal{M}$. Consequently, these
dimensions are precisely the exponents of $X$
having nonzero coefficients in the expansion of
the generating function
\begin{align*}
G(X)
=
\prod_{\substack{i\mid r\\i\notin\mathcal{N}_2}}
\left(
\sum_{k=0}^{\beta(i,2)}
X^{k\operatorname{ord}_i(2)}
\right)\times
\prod_{\substack{j\mid s\\j\notin\mathcal{N}_2}}
\left(
\sum_{k=0}^{\beta(j,2)}
X^{2k\operatorname{ord}_j(2)}
\right)\times
\prod_{\substack{m\mid t\\m\notin\mathcal{N}_2}}
\left(
\sum_{k=0}^{\beta(m,2)}
X^{3k\operatorname{ord}_m(2)}
\right).
\end{align*}
\end{remark}
\subsection{Enumeration} In this subsection, we count the non-separable free $\mathbb{F}_2RS$-cyclic code
of length $r+s+t$ whose hulls have same $2$-dimension denoted by $\ell$. According to the preceding
dimension formulas given in Theorem~\ref{thm:hull separable dimension}, the parameter selection of
$b_{ki}$, $d_{kj}$ and $e_{km}$ is determined by
the following expressions:
\begin{align*}
&\sum_{\substack{i\mid r\\i\notin \mathcal{N}_2}}
\operatorname{ord}_i(2)
\sum_{k=1}^{\beta(i,2)}b_{ki}
+2\sum_{\substack{j\mid s\\j\notin \mathcal{N}_2}}
\operatorname{ord}_j(2)
\sum_{k=1}^{\beta(j,2)}d_{kj}+
3\sum_{\substack{m\mid t\\m\notin \mathcal{N}_2}}
\operatorname{ord}_m(2)
\sum_{k=1}^{\beta(m,2)}e_{km},
\end{align*}
where $b_{ki},d_{kj},e_{km}\in\{0,1\}$.

Let $((b_{ki}))$ denote a vector whose entries are from the set $\{0,1\}$ and  indices satisfy
$i\mid r$, $i\notin \mathcal{N}_2$ and
$1\leq k\leq\beta(i,2)$, i.e.,
\[
((b_{ki})):=
(b_{ki})_{i\mid r,\ i\notin \mathcal{N}_2,\,
1\leq k\leq\beta(i,2)}.
\]
Similarly, let
\[
((d_{kj})):=
(d_{kj})_{j\mid s,\ j\notin \mathcal{N}_2,\,
1\leq k\leq\beta(j,2)}
\]
and
\[
((e_{km})):=
(e_{km})_{m\mid t,\ m\notin \mathcal{N}_2,\,
1\leq k\leq\beta(m,2)}.
\]
Denote by $(((b_{ki})),((d_{kj})),((e_{km})))$
the concatenation of the vectors $((b_{ki}))$,
$((d_{kj}))$ and $((e_{km}))$.

Put
\begin{align*}
A={}&
\sum_{\substack{i\mid r\\i\in \mathcal{N}_2,\ i\neq1}}
\gamma(i,2)
+\sum_{\substack{j\mid s\\j\in \mathcal{N}_2,\ j\neq1}}
\gamma(j,2)
+\sum_{\substack{m\mid t\\m\in \mathcal{N}_2,\ m\neq1}}
\gamma(m,2).
\end{align*}
\begin{theorem}\label{thm:sep enumeration}
Let $C_2$ be a non-separable free
$\mathbb{F}_2RS$-cyclic code described in
Theorem~\ref{thm:generator}.
Then the number of such codes whose hulls have
$2$-dimension $\ell$ is given by
\begin{align}\label{eq:enumeration-separable}
N(\ell)=
\sum_{\substack{
(((b_{ki})),((d_{kj})),((e_{km})))\\
\in h(\ell)}}
\left(
3\cdot 2^A
\prod_{\substack{i\mid r\\i\notin \mathcal{N}_2}}
\prod_{k=1}^{\beta(i,2)}2
\prod_{\substack{j\mid s\\j\notin \mathcal{N}_2}}
\prod_{k=1}^{\beta(j,2)}2
\prod_{\substack{m\mid t\\m\notin \mathcal{N}_2}}
\prod_{k=1}^{\beta(m,2)}2
\right),
\end{align}
where
\begin{align*}
h(\ell)=
\Bigg\{
&(((b_{ki})),((d_{kj})),((e_{km})))\ \Bigg|
\ b_{ki},d_{kj},e_{km}\in\{0,1\},\\
&\sum_{\substack{i\mid r\\i\notin \mathcal{N}_2}}
\operatorname{ord}_i(2)
\sum_{k=1}^{\beta(i,2)}b_{ki}
+
2\sum_{\substack{j\mid s\\j\notin \mathcal{N}_2}}
\operatorname{ord}_j(2)
\sum_{k=1}^{\beta(j,2)}d_{kj}+
3\sum_{\substack{m\mid t\\m\notin \mathcal{N}_2}}
\operatorname{ord}_m(2)
\sum_{k=1}^{\beta(m,2)}e_{km}
=\ell
\Bigg\},
\end{align*}
and $A$, $\mathcal{N}_2$, and $\beta$ are as defined above.
\end{theorem}

\begin{proof}
Our objective reduces to selecting the polynomials
$\eta_1(x)\in\mathbb{F}_2[x]/\langle x^r-1\rangle$,
$\eta_2(x)\in R[x]/\langle x^s-1\rangle$
and $F(x)\in S[x]/\langle x^t-1\rangle$
having the prescribed binary factorizations and
satisfying the dimensional constraint
\begin{align*}
\dim_2(\operatorname{Hull}(C_2))
={}&
\sum_{\substack{i\mid r\\i\notin \mathcal{N}_2}}
\operatorname{ord}_i(2)
\sum_{k=1}^{\beta(i,2)}b_{ki}+
2\sum_{\substack{j\mid s\\j\notin \mathcal{N}_2}}
\operatorname{ord}_j(2)
\sum_{k=1}^{\beta(j,2)}d_{kj}+
3\sum_{\substack{m\mid t\\m\notin \mathcal{N}_2}}
\operatorname{ord}_m(2)
\sum_{k=1}^{\beta(m,2)}e_{km}
=\ell,
\end{align*}
where
\begin{align*}
b_{ki}
&=2-\bigl(
\max\{v_{ki},1-w_{ki}\}
+\max\{w_{ki},1-v_{ki}\}
\bigr),\\
d_{kj}
&=2-\bigl(
\max\{y_{kj},1-z_{kj}\}
+\max\{z_{kj},1-y_{kj}\}
\bigr),\\
e_{km}
&=2-\bigl(
\max\{\alpha_{km},1-\delta_{km}\}
+\max\{\delta_{km},1-\alpha_{km}\}
\bigr).
\end{align*}
For given $b_{ki}$, $d_{kj}$ and $e_{km}$,
the values of $(v_{ki},w_{ki})$, $(y_{kj},z_{kj})$
and $(\alpha_{km},\delta_{km})$ are listed,
respectively, in the following tables:
\[
\begin{array}{c|c}
b_{ki}&(v_{ki},w_{ki})\\ \hline
0&(0,0),(1,1)\\
1&(0,1),(1,0)
\end{array}
\qquad
\begin{array}{c|c}
d_{kj}&(y_{kj},z_{kj})\\ \hline
0&(0,0),(1,1)\\
1&(0,1),(1,0)
\end{array}
\qquad
\begin{array}{c|c}
e_{km}&(\alpha_{km},\delta_{km})\\ \hline
0&(0,0),(1,1)\\
1&(0,1),(1,0)
\end{array}.
\]

Thus, for each given value of $b_{ki}$, $d_{kj}$
and $e_{km}$, there are exactly two possible
choices of the corresponding exponent pair.
Moreover, the exponents corresponding to the
self-reciprocal irreducible factors other than $x-1$
can be chosen independently in $2^A$ ways.

Hence, for a given
$(((b_{ki})),((d_{kj})),((e_{km})))$,
the number of polynomial selections is
\begin{equation}\label{eq:factor-selections}
2^A
\prod_{\substack{i\mid r\\i\notin \mathcal{N}_2}}
\prod_{k=1}^{\beta(i,2)}2
\prod_{\substack{j\mid s\\j\notin \mathcal{N}_2}}
\prod_{k=1}^{\beta(j,2)}2
\prod_{\substack{m\mid t\\m\notin \mathcal{N}_2}}
\prod_{k=1}^{\beta(m,2)}2.
\end{equation}

By the canonical generator representation,
distinct selections of $\eta_1(x)$, $\eta_2(x)$
and $F(x)$ determine distinct codes.

Moreover, for each fixed selection of
$\eta_1(x)$, $\eta_2(x)$ and $F(x)$,
there are three possible choices of
$q_2(x)\in\{1,u,1+u\}$.
These choices determine distinct codes.
Indeed, for every
$(a(x)\mid b(x)\mid c(x))\in C_2$,
we have $b(1)=q_2(x)\tau(c(1)).$
Since $F(1)=1$, the third generator gives a codeword
with $c(1)=1$ and $b(1)=q_2(x)$.
Thus, distinct choices of $q_2(x)$ determine
distinct codes.
Furthermore, by
Theorem~\ref{thm:hull separable dimension},
the $2$-dimension of $\operatorname{Hull}(C_2)$
is independent of the choice of $q_2(x)$.

Therefore, the number of codes whose hulls have
$2$-dimension $\ell$ is obtained by multiplying
Eq.~\eqref{eq:factor-selections} by $3$ and summing
over all
$(((b_{ki})),((d_{kj})),((e_{km})))$
belonging to the set $h(\ell)$.
Consequently, we obtain
\[
N(\ell)=
\sum_{\substack{
(((b_{ki})),((d_{kj})),((e_{km})))\\
\in h(\ell)}}
\left(
3\cdot 2^A
\prod_{\substack{i\mid r\\i\notin \mathcal{N}_2}}
\prod_{k=1}^{\beta(i,2)}2
\prod_{\substack{j\mid s\\j\notin \mathcal{N}_2}}
\prod_{k=1}^{\beta(j,2)}2
\prod_{\substack{m\mid t\\m\notin \mathcal{N}_2}}
\prod_{k=1}^{\beta(m,2)}2
\right).
\]
\end{proof}



\begin{theorem}\label{thm:remaining-enumeration}
Let $C_1,C_3,C_4$, and $C_5$ be the non-separable
free $\mathbb{F}_2RS$-cyclic codes described in
Theorem~\ref{thm:generator}.
For $a\in\{1,3,4,5\}$, let $N_a(\ell)$ denote
the number of codes of type $C_a$ whose hulls
have $2$-dimension $\ell$. Then
\[
\begin{aligned}
N_1(\ell)&=2^{A+B}|h(\ell)|,\quad
N_3(\ell)=2^{A+B+1}|h(\ell)|,\\
N_4(\ell)&=2^{A+B+1}|h(\ell)|,
N_5(\ell)=6\cdot 2^{A+B}|h(\ell)|,
\end{aligned}
\]
where $A$ and $h(\ell)$ are as defined in
Theorem~\ref{thm:sep enumeration}, and
$B=
\sum_{\substack{i\mid r\\i\notin\mathcal{N}_2}}
\beta(i,2)
+
\sum_{\substack{j\mid s\\j\notin\mathcal{N}_2}}
\beta(j,2)
+
\sum_{\substack{k\mid t\\k\notin\mathcal{N}_2}}
\beta(k,2).$
\end{theorem}
\begin{proof}
For $C_3$ and $C_4$, the additional factor $2$
arises from the two possible choices of the exponent
of $x-1$ in $F(x)$ and $G_2(x)$, respectively.
For $C_5$, the additional factor $6$ arises from
the two possible choices of the exponent of $x-1$
in $G_1(x)$ and the three possible choices of
$q_2(x)\in\{1,u,1+u\}$. Therefore, the proof proceeds along the same lines as that of
Theorem~\ref{thm:sep enumeration}.
\end{proof}
Moreover, the total number of non-separable free
$\mathbb{F}_2RS$-cyclic codes whose hulls have
$2$-dimension $\ell$ is given by
$N_{\mathrm{total}}(\ell)
=\sum_{a=1}^{5}N_a(\ell)
=14\cdot 2^{A+B}|h(\ell)|.$
\begin{remark}
Using generating functions, the cardinality of
$h(\ell)$ can be determined by extracting the
coefficient of $X^\ell$ from the expansion of
\begin{align*}
G(X)
=
\prod_{\substack{i\mid r\\i\notin\mathcal{N}_2}}
\left(1+X^{\operatorname{ord}_i(2)}\right)^{\beta(i,2)}
\prod_{\substack{j\mid s\\j\notin\mathcal{N}_2}}
\left(1+X^{2\operatorname{ord}_j(2)}\right)^{\beta(j,2)}\times
\prod_{\substack{m\mid t\\m\notin\mathcal{N}_2}}
\left(1+X^{3\operatorname{ord}_m(2)}\right)^{\beta(m,2)}.
\end{align*}
Thus, $|h(\ell)|=[X^\ell]G(X)$, where
$[X^\ell]G(X)$ denotes the coefficient of $X^\ell$
in $G(X)$.
\end{remark}
Consequently, the total number of non-separable
free $\mathbb{F}_2RS$-cyclic codes whose hulls have
$2$-dimension $\ell$ is given by
$N_{\mathrm{total}}(\ell)
=14\cdot 2^{A+B}[X^\ell]G(X).$
\begin{example}\label{ex:enumeration}
Let $r=7$, $s=15$, and $t=23$. Clearly, $r,s,t$
are pairwise coprime odd positive integers.
We investigate the possible $2$-dimensions and
enumeration of non-separable free
$\mathbb{F}_2RS$-cyclic codes $C_2$ with hulls
of a prescribed $2$-dimension.

Since $7,15,23\notin\mathcal{N}_2$ and
$3,5\in\mathcal{N}_2$, we have
$\operatorname{ord}_7(2)=3$,
$\operatorname{ord}_{15}(2)=4$, and
$\operatorname{ord}_{23}(2)=11$.
Moreover,
$\beta(7,2)=\beta(15,2)=\beta(23,2)=1$
and $\gamma(3,2)=\gamma(5,2)=1$.
Consequently,
$A=\gamma(3,2)+\gamma(5,2)=2$.
By Algorithm~\ref{alg:hull-dimension}, all possible
$2$-dimensions of the separable hulls are of the form
$\ell=3b_7+8d_{15}+33e_{23},$
where $b_7,d_{15},e_{23}\in\{0,1\}$.

The possible values of $\ell$ correspond to
the exponents of $X$ in the expansion of the
generating function
\begin{align*}
G(X)
=(1+X^3)(1+X^8)(1+X^{33})=1+X^3+X^8+X^{11}+X^{33}
+X^{36}+X^{41}+X^{44}.
\end{align*}
Thus, the possible $2$-dimensions of the separable
hulls are $0,3,8,11,33,36,41,$ and $44$.

We now determine the number of non-separable free
$\mathbb{F}_2RS$-cyclic codes $C_2$ whose
separable hulls have $2$-dimension $11$.
First, we consider
\[
h(11)=
\left\{
(b_{1,7},d_{1,15},e_{1,23})\in\{0,1\}^3
\;\Bigm|\;
3b_{1,7}+8d_{1,15}+33e_{1,23}=11
\right\}.
\]
Since the coefficient of $X^{11}$ in $G(X)$
is $1$, we obtain $|h(11)|=1$ and
$h(11)=\{(1,1,0)\}$.

Therefore, by Theorem~\ref{thm:sep enumeration},
the number of non-separable free
$\mathbb{F}_2RS$-cyclic codes $C_2$ whose
separable hulls have $2$-dimension $11$ is
$N(11)=3\cdot2^2\cdot2\cdot2\cdot2=96.$
\end{example}


\section{Average 2-dimension of hulls}
The hull of a code plays an important role in coding
theory, particularly in the characterization of LCD
codes. Moreover, the complexity of several computational
problems, such as code equivalence testing and the
determination of automorphism groups, depends
exponentially on the hull dimension \cite{leon1979algorithm, li2025hulls}. Since codes of
the same length may have hulls of different
$2$-dimensions, studying their average value provides
insight into the expected computational complexity
of these problems. Motivated by these considerations, in this subsection, we investigate the average $2$-dimension of the
separable hulls of non-separable $\mathbb{F}_2RS$-cyclic
codes. We first derive the average $2$-dimension for
the codes of type $C_2$. Using the corresponding
enumeration results, we then observe that the same
formula also holds for the codes of types
$C_1$, $C_3$, $C_4$, and $C_5$.

Let $\mathcal{C}(r,s,t)$  denote the collections
of non-separable free $\mathbb{F}_2RS$-cyclic codes
of length $r+s+t$ with separable 
hulls. Whenever these collections are
nonempty, the corresponding average $2$-dimensions
are defined by
\[
\mathcal{E}(r,s,t)
=
\frac{
\displaystyle\sum_{\mathcal{C}\in\mathcal{C}(r,s,t)}
\dim_2(\operatorname{Hull}(\mathcal{C}))
}{
|\mathcal{C}(r,s,t)|
}.
\]
To compute these averages, we consider each collection
as a probability space in which every code is equally
likely to be chosen. Let $Y$  be the random variables representing
the $2$-dimensions of the hulls of randomly chosen
codes from the respective collections. Then
$\mathcal{E}(r,s,t)
={E}(Y)$
where ${E}$ denotes the expectation of a random variable.

\begin{lemma}
Let $(v_{ki},w_{ki})$, $(y_{kj},z_{kj})$
and $(\alpha_{km},\delta_{km})$ be
independently and uniformly selected from
$\{(0,0),(0,1),(1,0),(1,1)\}$.
Then
\begin{enumerate}
\item[(i)]
\[
{E}\Big(2-\max\{v_{ki},1-w_{ki}\}
-\max\{w_{ki},1-v_{ki}\}\Big)
=\frac12.
\]

\item[(ii)]
\[
{E}\Big(2-\max\{y_{kj},1-z_{kj}\}
-\max\{z_{kj},1-y_{kj}\}\Big)
=\frac12.
\]

\item[(iii)]
\[
{E}\Big(2-\max\{\alpha_{km},1-\delta_{km}\}
-\max\{\delta_{km},1-\alpha_{km}\}\Big)
=\frac12.
\]
\end{enumerate}
\end{lemma}

\begin{proof}
Consider $b_{ki}=2-\max\{v_{ki},1-w_{ki}\}
-\max\{w_{ki},1-v_{ki}\}.$
The possible values of $b_{ki}$ corresponding to
the exponent pairs $(v_{ki},w_{ki})$ are given
in the following table:
\[
\begin{array}{c|c|c}
v_{ki}&w_{ki}&b_{ki}\\ \hline
0&0&0\\
0&1&1\\
1&0&1\\
1&1&0
\end{array}
\]
Since the four exponent pairs are equally likely,
we obtain
${E}(b_{ki})
=0\cdot\frac24+1\cdot\frac24
=\frac12.$
Similarly, we obtain
${E}(d_{kj})=\frac12$ and
${E}(e_{km})=\frac12$.
\end{proof}

\begin{theorem} \label{thm:average sep}
Suppose that
$\mathcal{C}(r,s,t)$ is nonempty
and its hulls admit the generator representation
given in Theorem~\ref{thm:separable-hull-case1}. Then the average
$2$-dimension of the separable hulls of
non-separable free $\mathbb{F}_2RS$-cyclic
codes is
\[
\begin{aligned}
\mathcal{E}(r,s,t)
={}&
\frac14
\sum_{\substack{i\mid r\\i\notin \mathcal{N}_2}}
\phi(i)
+\frac12
\sum_{\substack{j\mid s\\j\notin \mathcal{N}_2}}
\phi(j)
+\frac34
\sum_{\substack{m\mid t\\m\notin \mathcal{N}_2}}
\phi(m),
\end{aligned}
\]
where $\phi$ denotes Euler's totient function.
\end{theorem}

\begin{proof}
Consider the collection
$\mathcal{C}(r,s,t)$ as a probability
space equipped with the uniform probability
distribution. Let $Y$ be the random
variable representing the $2$-dimension of the hull
of a code $C_2$ randomly selected from
$\mathcal{C}(r,s,t)$.
By the preceding enumeration results, the
corresponding exponent pairs are uniformly
distributed.

By the hull-dimension formula, we have
\[
\begin{aligned}
Y
=
\sum_{\substack{i\mid r\\i\notin \mathcal{N}_2}}
\operatorname{ord}_i(2)
\sum_{k=1}^{\beta(i,2)}b_{ki}
+2\sum_{\substack{j\mid s\\j\notin \mathcal{N}_2}}
\operatorname{ord}_j(2)
\sum_{k=1}^{\beta(j,2)}d_{kj}+3\sum_{\substack{m\mid t\\m\notin \mathcal{N}_2}}
\operatorname{ord}_m(2)
\sum_{k=1}^{\beta(m,2)}e_{km}.
\end{aligned}
\]
Using the linearity of expectation, we obtain
\[
\begin{aligned}
{E}(Y)
=
\sum_{\substack{i\mid r\\i\notin \mathcal{N}_2}}
\operatorname{ord}_i(2)
\sum_{k=1}^{\beta(i,2)}{E}(b_{ki})+2\sum_{\substack{j\mid s\\j\notin \mathcal{N}_2}}
\operatorname{ord}_j(2)
\sum_{k=1}^{\beta(j,2)}{E}(d_{kj})+3\sum_{\substack{m\mid t\\m\notin \mathcal{N}_2}}
\operatorname{ord}_m(2)
\sum_{k=1}^{\beta(m,2)}{E}(e_{km}).
\end{aligned}
\]
By the preceding lemma, we have
\[
{E}(b_{ki})
={E}(d_{kj})
={E}(e_{km})
=\frac12.
\]
Consequently,
\[
\begin{aligned}
{E}(Y)
=
\frac12
\sum_{\substack{i\mid r\\i\notin \mathcal{N}_2}}
\operatorname{ord}_i(2)\beta(i,2)+
\sum_{\substack{j\mid s\\j\notin \mathcal{N}_2}}
\operatorname{ord}_j(2)\beta(j,2)+\frac32
\sum_{\substack{m\mid t\\m\notin \mathcal{N}_2}}
\operatorname{ord}_m(2)\beta(m,2).
\end{aligned}
\]
Since
$\beta(n,2)=\frac{\phi(n)}
{2\operatorname{ord}_n(2)}$, we obtain
\[
\begin{aligned}
{E}(Y)
={}&
\frac14
\sum_{\substack{i\mid r\\i\notin \mathcal{N}_2}}
\phi(i)
+\frac12
\sum_{\substack{j\mid s\\j\notin \mathcal{N}_2}}
\phi(j)
+\frac34
\sum_{\substack{m\mid t\\m\notin \mathcal{N}_2}}
\phi(m).
\end{aligned}
\]
Therefore, by the definition of
$\mathcal{E}(r,s,t)$, we have
\[
\begin{aligned}
\mathcal{E}(r,s,t)
={}&
\frac14
\sum_{\substack{i\mid r\\i\notin \mathcal{N}_2}}
\phi(i)
+\frac12
\sum_{\substack{j\mid s\\j\notin \mathcal{N}_2}}
\phi(j)
+\frac34
\sum_{\substack{m\mid t\\m\notin \mathcal{N}_2}}
\phi(m).
\end{aligned}
\]
\end{proof}

We now derive upper and lower bounds on the
average $2$-dimensions obtained in the preceding
theorems. Let
\[
T_r=\sum_{\substack{i\mid r\\i\in \mathcal{N}_2}}\phi(i),
\qquad
T_s=\sum_{\substack{j\mid s\\j\in \mathcal{N}_2}}\phi(j),
\qquad
T_t=\sum_{\substack{m\mid t\\m\in \mathcal{N}_2}}\phi(m).
\]
Since $\sum_{d\mid n}\phi(d)=n$, by
Theorems~\ref{thm:average sep}, we have
\begin{align}
\mathcal{E}(r,s,t)
&=\frac{r-T_r}{4}
+\frac{s-T_s}{2}
+\frac{3(t-T_t)}{4},\label{eq:average-sep-bound}
\end{align}

\begin{theorem}\label{thm: upper bounds}[Upper bounds]
Under the same assumptions as in
Theorems~\ref{thm:average sep}, we have
$\mathcal{E}(r,s,t)
\leq \frac{r}{4}+\frac{s}{2}
+\frac{3t}{4}-\frac32.$

\end{theorem}

\begin{proof}
Since $1\in \mathcal{N}_2$ and $\phi(1)=1$, we have
$T_r,T_s,T_t\geq1$. Therefore, the desired
inequalities follow directly from
\eqref{eq:average-sep-bound}.
\end{proof}
\begin{example}
Let $r=7$, $s=15$, and $t=23$. From the
factorizations given in Example~\ref{ex:enumeration},
we have $T_r=1$, $T_s=7$, and $T_t=1$.
By Theorem~\ref{thm:average sep}, we obtain
\begin{align*}
\mathcal{E}(7,15,23)
&=\frac{7-1}{4}+\frac{15-7}{2}
+\frac{3(23-1)}{4}=22.
\end{align*}
On the other hand, from
Example~\ref{ex:enumeration}, we have
\[
N(0)=N(3)=N(8)=N(11)
=N(33)=N(36)=N(41)=N(44)=96.
\]
Furthermore,
$|\mathcal{C}(7,15,23)|
=8\cdot96=768.$
Consequently,
\begin{align*}
\mathcal{E}(7,15,23)
&=
\frac{
\displaystyle\sum_{C_2\in
\mathcal{C}(7,15,23)}
\dim_2(\operatorname{Hull}(C_2))
}{
|\mathcal{C}(7,15,23)|
}\\
&=\frac{1}{768}
\big(0\cdot96+3\cdot96+8\cdot96+11\cdot96
+33\cdot96+36\cdot96+41\cdot96+44\cdot96\big)\\
&=22,
\end{align*}
which agrees with Theorem~\ref{thm:average sep}.
\end{example}


To obtain lower bounds on
$\mathcal{E}(r,s,t)$, we use
the following result.

\begin{lemma} \cite[Theorem 5.8]{shukla2026hulls}\label{lem:lower-bound}
Let $n$ be an odd positive integer and put
$T_n=\sum_{\substack{d\mid n\\d\in \mathcal{N}_2}}\phi(d).$ Then the following statements hold:
\begin{enumerate}
\item[(i)] If $n\in \mathcal{N}_2$, then $T_n=n$.

\item[(ii)] If $n\notin \mathcal{N}_2$, then, $T_n\leq\frac{2n-9}{3}.$
\end{enumerate}
\end{lemma}

\begin{theorem}\label{thm:lowe bound}[Lower bounds]
Under the same assumptions as in
Theorems~\ref{thm:average sep}, the following statements
hold:
\begin{enumerate}

\item[(i)] If $r,s,t\in \mathcal{N}_2$, then $\mathcal{E}(r,s,t)=0.$

\item[(ii)] If $r\notin \mathcal{N}_2$ and $s,t\in \mathcal{N}_2$,
then $\mathcal{E}(r,s,t)
\geq\frac{r}{12}+\frac34.$

\item[(iii)] If $s\notin \mathcal{N}_2$ and $r,t\in \mathcal{N}_2$,
then $\mathcal{E}(r,s,t)
\geq\frac{s}{6}+\frac32.$

\item[(iv)] If $t\notin \mathcal{N}_2$ and $r,s\in \mathcal{N}_2$,
then $\mathcal{E}(r,s,t)
\geq\frac{t}{4}+\frac94.$

\item[(v)] If $r,s\notin \mathcal{N}_2$ and $t\in \mathcal{N}_2$,
then $\mathcal{E}(r,s,t)
>\frac{r}{12}+\frac{s}{6}+\frac94.$

\item[(vi)] If $r,t\notin \mathcal{N}_2$ and $s\in \mathcal{N}_2$,
then $\mathcal{E}(r,s,t)
>\frac{r}{12}+\frac{t}{4}+3.$

\item[(vii)] If $s,t\notin \mathcal{N}_2$ and $r\in \mathcal{N}_2$,
then $\mathcal{E}(r,s,t)
>\frac{s}{6}+\frac{t}{4}+\frac{15}{4}.$

\item[(viii)] If $r,s,t\notin \mathcal{N}_2$, then $\mathcal{E}(r,s,t)
>\frac{r}{12}+\frac{s}{6}
+\frac{t}{4}+\frac92.$
\end{enumerate}
\end{theorem}

\begin{proof}
If $n\in \mathcal{N}_2$, then every positive divisor of
$n$ also belongs to $\mathcal{N}_2$. Consequently, $T_n=\sum_{d\mid n}\phi(d)=n.$
Thus, if $r,s,t\in \mathcal{N}_2$, we have $T_r=r$,
$T_s=s$, and $T_t=t$. Substituting these
values into \eqref{eq:average-sep-bound},
we obtain $\mathcal{E}(r,s,t)=0.$
On the other hand, if $n\notin \mathcal{N}_2$, then
by lemma~\ref{lem:lower-bound}, $T_n\leq\frac{2n-9}{3},$
which implies $n-T_n\geq\frac{n+9}{3}.$
In particular, if $r\notin \mathcal{N}_2$ and $s,t\notin \mathcal{N}_2$, then
by \eqref{eq:average-sep-bound}, we obtain
\begin{align*}
\mathcal{E}(r,s,t)
=\frac{r-T_r}{4}
+\frac{s-T_s}{2}
+\frac{3(t-T_t)}{4}
\geq\frac{r+9}{12}=\frac{r}{12}+\frac{3}{4}.
\end{align*}
The remaining cases follow similarly.
\end{proof}


\begin{example}\label{example:lower and upper}
Let $r=11$, $s=15$, and $t=13$. Then
$11,13\in\mathcal{N}_2$, $15\notin\mathcal{N}_2$, and
$T_r=11,$ $T_s=7,$ $T_t=13.$
Substituting these values into
\eqref{eq:average-sep-bound}, we obtain
$\mathcal{E}(11,15,13)=4.$
Since this corresponds to case {\rm(iii)} of
Theorem~\ref{thm:lowe bound}, the lower bound is
$\frac{s}{6}+\frac32
=\frac{15}{6}+\frac32=4.$
Thus, $\mathcal{E}(11,15,13)$
attains its lower bound.

Similarly, by taking $(r,s,t)=(3,5,11)$,
$(15,11,13)$, and $(11,13,15)$, we observe
that the corresponding lower bounds of
$\mathcal{E}(r,s,t)$ in cases
{\rm(i)}, {\rm(ii)}, and {\rm(iv)}, respectively,
are attained.

On the other hand, for $(r,s,t)=(7,23,31)$,
we have $T_r=T_s=T_t=1$. Consequently,
$\mathcal{E}(7,23,31)
=\frac{7-1}{4}+\frac{23-1}{2}
+\frac{3(31-1)}{4}=35,$
which coincides with the upper bound
$\frac{7}{4}+\frac{23}{2}
+\frac{3(31)}{4}-\frac32=35.$
Thus, $\mathcal{E}(7,23,31)$ attain their respective upper bounds.
\end{example}

However, the lower bounds in cases {\rm(v)},
{\rm(vi)}, {\rm(vii)}, and {\rm(viii)} of
Theorem~\ref{thm:lowe bound} are not attained.
Indeed, equality in
$T_n\leq\frac{2n-9}{3}$ for
$n\notin\mathcal{N}_2$ holds for $n=15$ because 
$T_{15}=\phi(1)+\phi(3)+\phi(5)
=7=\frac{2\cdot15-9}{3}.$
Thus, attaining the lower bound in any of these
four cases requires at least two of the parameters
$r,s,t$ to be equal to $15$, which contradicts
the assumption that $r,s,t$ are pairwise coprime.
Consequently, the lower bounds in cases
{\rm(i)}--{\rm(iv)} are sharp, whereas those in
cases {\rm(v)}--{\rm(viii)} are not attained.
In Table~\ref{tab:average-bounds}, we compare
the values of $\mathcal{E}(r,s,t)$
 with their corresponding lower and upper bounds for several
pairwise coprime odd positive integers $r,s,t$.

\begin{table}[htbp]
\centering
\caption{Comparison of the average $2$-dimensions
$\mathcal{E}(r,s,t)$ of separable hulls
of non-separable $\mathbb{F}_2RS$-cyclic codes with
their corresponding lower and upper bounds.}
\label{tab:average-bounds}
\small
\setlength{\tabcolsep}{6pt}
\renewcommand{\arraystretch}{1.3}
\begin{tabular}{ccc|ccc}
\hline
& & & \multicolumn{3}{c}{Separable hulls}\\
\cline{4-6}
$(r,s,t)$ & $(T_r,T_s,T_t)$ &
\shortstack{Case of Theorem\\\ref{thm:lowe bound}} &
$\mathcal{E}(r,s,t)$ & Lower & Upper\\
\hline

$(3,5,11)$   & $(3,5,11)$  & (i)
& $0$   & $0$       & $10$\\

$(15,11,13)$ & $(7,11,13)$ & (ii)
& $2$   & $2$       & $17.5$\\

$(11,15,13)$ & $(11,7,13)$ & (iii)
& $4$   & $4$       & $18.5$\\

$(11,13,15)$ & $(11,13,7)$ & (iv)
& $6$   & $6$       & $19$\\

$(7,15,11)$  & $(1,7,11)$  & (v)
& $5.5$ & $5.3333$  & $16$\\

$(7,11,15)$  & $(1,11,7)$  & (vi)
& $7.5$ & $7.3333$  & $17$\\

$(11,7,15)$  & $(11,1,7)$  & (vii)
& $9$   & $8.6667$  & $16$\\

$(7,15,23)$  & $(1,7,1)$   & (viii)
& $22$  & $13.3333$ & $25$\\

$(7,23,31)$  & $(1,1,1)$   & (viii)
& $35$  & $16.6667$ & $35$\\
\hline
\end{tabular}
\end{table}
\section{Conclusion}

In this article, we investigated the algebraic structure
of separable  hulls of non-separable free
$\mathbb{F}_2RS$-cyclic codes of length $r+s+t$,
where $r$, $s$, and $t$ are pairwise coprime integers. We first
determined the generator polynomials of non-separable free
$\mathbb{F}_2RS$-cyclic codes in Theorem~\ref{thm:generator}, and their duals
in Theorem~\ref{thm:dual-case1}, respectively.
Using these generator representations, we studied
the generator polynomials of 
separable hulls in Theorem~\ref{thm:separable-hull-case1}. Furthermore, we determined the possible
$2$-dimensions of separable hulls
in  Theorem~\ref{thm:hull separable dimension}. Enumeration formulas for non-separable
$\mathbb{F}_2RS$-cyclic codes whose hulls
have a prescribed $2$-dimension were established
in Theorem~\ref{thm:sep enumeration}.
We also investigated the average $2$-dimensions
of separable  hulls, denoted by
$\mathcal{E}(r,s,t)$,
and derived explicit formulas under the corresponding
assumptions in Theorem~\ref{thm:average sep}. Moreover, upper
and lower bounds for these average $2$-dimensions
were established in Theorem~\ref{thm: upper bounds}
and Theorem~\ref{thm:lowe bound}, respectively.
In Example~\ref{example:lower and upper}, we
illustrated that these average $2$-dimensions attain
their respective upper and lower bounds for
particular choices of $r,s,t$. Finally, in Table~\ref{tab:average-bounds}, we compared the average $2$-dimensions of separable hulls with their corresponding
lower and upper bounds for several choices of
pairwise coprime odd positive integers $r,s,t$.

As a direction for future research, it would be worthwhile
to investigate and characterize the non-separable hulls of
$\mathbb{F}_2RS$-cyclic codes of length $r+s+t$, where
$r$, $s$, and $t$ are arbitrary positive integers, not
necessarily pairwise coprime. The present study can also
be extended to non-free $\mathbb{F}_2RS$-cyclic codes.
Another interesting direction would be to explore the
construction of maximum distance separable (MDS)
entanglement-assisted quantum error-correcting codes
(EAQECCs) using suitable Gray images of these codes
and the structural properties of their hulls.

\section*{Acknowledgement}
Seema Antil gratefully acknowledges the financial
support received from the Ministry of Education,
Government of India, and partial support under
the FIST program of the Department of Science
and Technology (DST), Government of India
(Reference No. SR/FST/MS-I/2018/22(C)). Manju Khan acknowledges the financial support of ANRF \linebreak(File no. MTR/2022/000616).
\section*{Conflict of Interest}
The authors declare no conflict of interest.

\end{document}